\documentclass[a4paper]{article}   %

\def\doclanguage{english}               %
\ifdefined\SHOWLABELS\else
    \def\FINAL{}     %
\fi
\makeatletter

\newif\ifnotes      \notestrue
\newif\ifshowlabels \showlabelsfalse
\ifdefined\FINAL      \notesfalse     \fi
\ifdefined\SHOWLABELS \showlabelstrue \fi
\ifdefined\FINAL      \showlabelsfalse\fi

\ifdefined\doclanguage\else\def\doclanguage{english}\fi
\def\tpl@polish{polish}

\ifx\doclanguage\tpl@polish
    \def\tpl@babel{polish}
    \def\txtTheorem{Twierdzenie}      \def\txtTheorems{Twierdzenia}
    \def\txtLemma{Lemat}              \def\txtLemmas{Lematy}
    \def\txtProposition{Stwierdzenie} \def\txtPropositions{Stwierdzenia}
    \def\txtCorollary{Wniosek}        \def\txtCorollaries{Wnioski}
    \def\txtDefinition{Definicja}     \def\txtDefinitions{Definicje}
    \def\txtAssumption{Założenie}     \def\txtAssumptions{Założenia}
    \def\txtRemark{Uwaga}             \def\txtRemarks{Uwagi}
    \def\txtExample{Przykład}         \def\txtExamples{Przykłady}
    \def\txtExercise{Zadanie}         \def\txtExercises{Zadania}
    \def\txtNotation{Oznaczenia}
    \def\txtStep{Krok}                \def\txtSteps{Kroki}
    
\else
    \def\tpl@babel{british}
    \def\txtTheorem{Theorem}          \def\txtTheorems{Theorems}
    \def\txtLemma{Lemma}              \def\txtLemmas{Lemmas}
    \def\txtProposition{Proposition}  \def\txtPropositions{Propositions}
    \def\txtCorollary{Corollary}      \def\txtCorollaries{Corollaries}
    \def\txtDefinition{Definition}    \def\txtDefinitions{Definitions}
    \def\txtAssumption{Assumption}    \def\txtAssumptions{Assumptions}
    \def\txtRemark{Remark}            \def\txtRemarks{Remarks}
    \def\txtExample{Example}          \def\txtExamples{Examples}
    \def\txtExercise{Exercise}        \def\txtExercises{Exercises}
    \def\txtNotation{Notation}
    \def\txtStep{Step}                \def\txtSteps{Steps}
    
\fi
\makeatother

\usepackage{amsmath}
\usepackage{amssymb}   %
\usepackage{amsthm}
\makeatletter
\edef\tpl@tmp{\noexpand\usepackage[\tpl@babel]{babel}}\tpl@tmp
\makeatother
\usepackage{csquotes}   %

\usepackage{amsxtra}
\usepackage{mathtools}
\usepackage{mleftright}
\mleftright
\usepackage{stackengine} %

\usepackage{etoolbox}

\usepackage{xcolor}
\usepackage{graphicx}
\usepackage{standalone}
\usepackage{tikz}
\usetikzlibrary{arrows.meta, calc, patterns}
\usepackage{pgfplots}
\pgfplotsset{compat=1.18}

\usepackage{caption}
\usepackage{subcaption}
\usepackage{array}
\usepackage{booktabs}
\usepackage[shortlabels]{enumitem}

\usepackage[backend=biber, style=numeric, sortcites=true, url=false,
    giveninits, maxbibnames=10]{biblatex}
\AtEveryBibitem{%
    \clearfield{isbn}%
    \clearfield{issn}%
    \clearfield{month}%
    \clearfield{series}%
    \clearfield{urldate}%
    \clearfield{pubstate}%
    \clearfield{url}%
    \ifentrytype{book}{}{%
        \clearlist{publisher}%
        \clearname{editor}%
    }%
}

\usepackage[hypertexnames=false]{hyperref}
\hypersetup{
    colorlinks=true,
    linkcolor=black,
    urlcolor=black,
    citecolor=black,
    filecolor=black
}
\usepackage{aliascnt}   %
\usepackage[nameinlink]{cleveref}
\usepackage[all]{nowidow}
\usepackage{microtype}
\newlength{\tplTextWidth}   
\newlength{\tplDraftLeft}   
\newlength{\tplNoteSep}     
\newlength{\tplNoteWidth}   

\ifnotes
    \usepackage[a4paper, top=2cm, bottom=2cm, heightrounded,
        left=\tplDraftLeft, textwidth=\tplTextWidth,
        marginparsep=\tplNoteSep, marginparwidth=\tplNoteWidth]{geometry}
\else
    \usepackage[a4paper, top=2cm, bottom=2cm, heightrounded,
        textwidth=\tplTextWidth, hcentering,
        marginparsep=\tplNoteSep, marginparwidth=20mm]{geometry}  %
\fi

\makeatletter
\@ifundefined{chapter}%
    {\newtheorem{theorem}{\txtTheorem}[section]}%
    {\newtheorem{theorem}{\txtTheorem}[chapter]}
\makeatother

\NewDocumentCommand{\tplshared}{m m m m}{%
    \theoremstyle{#2}%
    \newaliascnt{#1}{theorem}%
    \newtheorem{#1}[#1]{#3}%
    \aliascntresetthe{#1}%
    \crefname{#1}{#3}{#4}\Crefname{#1}{#3}{#4}%
    \AtBeginEnvironment{#1}{\def\thmitemname{#3}}}

\crefname{theorem}{\txtTheorem}{\txtTheorems}
\Crefname{theorem}{\txtTheorem}{\txtTheorems}
\tplshared{lemma}{plain}{\txtLemma}{\txtLemmas}
\tplshared{proposition}{plain}{\txtProposition}{\txtPropositions}
\tplshared{corollary}{plain}{\txtCorollary}{\txtCorollaries}
\tplshared{definition}{definition}{\txtDefinition}{\txtDefinitions}
\tplshared{assumption}{definition}{\txtAssumption}{\txtAssumptions}
\tplshared{remark}{remark}{\txtRemark}{\txtRemarks}
\tplshared{example}{remark}{\txtExample}{\txtExamples}
\tplshared{exercise}{definition}{\txtExercise}{\txtExercises}
\theoremstyle{remark}

\theoremstyle{plain}

\newcommand{\remarkend}{\leavevmode\unskip\nobreak\hfill\ensuremath{\diamond}}
\AtEndEnvironment{remark}{\remarkend}
\AtEndEnvironment{example}{\remarkend}

\AtBeginEnvironment{theorem}{\def\thmitemname{\txtTheorem}}
\newcommand{\thmitemname}{}

\newlist{enumassumption}{enumerate}{1}
\setlist[enumassumption]{label=(\alph*),
    ref=\thmitemname~\thetheorem(\alph*)}
\newlist{enumconclusion}{enumerate}{1}
\setlist[enumconclusion]{label=(\roman*),
    ref=\thmitemname~\thetheorem(\roman*)}
\crefformat{enumassumptioni}{#2#1#3}\Crefformat{enumassumptioni}{#2#1#3}
\crefformat{enumconclusioni}{#2#1#3}\Crefformat{enumconclusioni}{#2#1#3}

\newcommand{\assumlabel}[1]{(#1\theenumi)}

\newcounter{prstep}
\newcounter{prsubstep}[prstep]
\renewcommand{\theprstep}{\arabic{prstep}}

\newcounter{prproof}  %
\AtBeginEnvironment{proof}{\stepcounter{prproof}\setcounter{prstep}{0}}

\newcommand{\proofstep}[2][]{%
    \refstepcounter{prstep}%
    \ifstrempty{#1}{}{\label{#1}}%
    \ifnum\value{prstep}>1 \medskip\fi
    \noindent\textbf{\txtStep\ \theprstep. #2}}

\crefname{prstep}{\txtStep}{\txtSteps}
\Crefname{prstep}{\txtStep}{\txtSteps}
\crefname{prsubstep}{\txtStep}{\txtSteps}
\Crefname{prsubstep}{\txtStep}{\txtSteps}
\DeclarePairedDelimiter\norm\lVert\rVert
\DeclarePairedDelimiter\abs\lvert\rvert

\DeclarePairedDelimiterX\ip[2]\langle\rangle{#1,#2}     %
\DeclarePairedDelimiterX\dual[2]\langle\rangle{#1,#2}   %

\newcommand{\bb}[1]{\mathbb{#1}}
\newcommand{\N}{\bb{N}}
\newcommand{\Z}{\bb{Z}}
\newcommand{\Q}{\bb{Q}}
\newcommand{\R}{\bb{R}}
\newcommand{\C}{\bb{C}}
\newcommand{\K}{\bb{K}}          %

\newcommand{\ind}{\mathbf{1}}    %

\newcommand{\weakconv}{\rightharpoonup}

\newcommand{\dd}{\,\mathrm{d}}   %

\DeclareMathOperator{\dist}{dist}

\DeclareMathOperator*{\supp}{supp}
\DeclareMathOperator*{\esssup}{ess\,sup}

\newcommand{\suchthat}{\colon\,}   %
\newcommand{\map}{\colon}          %

\NewDocumentCommand{\HolderSpace}{o m m}{C^{#2,#3}\IfValueT{#1}{(#1)}}
\NewDocumentCommand{\HolderNorm}{o m m m}{\norm{#2}_{C^{#3,#4}\IfValueT{#1}{(#1)}}}
\NewDocumentCommand{\HolderSemi}{o m m m}{[#2]_{C^{#3,#4}\IfValueT{#1}{(#1)}}}
\NewDocumentCommand{\SupNorm}{o m}{\norm{#2}_{C^0\IfValueT{#1}{(#1)}}}

\newcommand{\ve}{\varepsilon}

\renewcommand{\rho}{\varrho}
\newcommand{\kernel}{{K}}
\newcommand{\smoothK}{{\kernel^\ve}}
\newcommand{\smoothV}{{V^\ve}}
\newcommand{\majorant}{{\overline{\kernel}}}

\newcommand{\smoothU}{{U^\ve}}
\newcommand{\smoothP}{{P^\ve}}

\newcommand{\zext}[1]{\widetilde{#1}}

\NewDocumentCommand{\mollifier}{ o }{%
    \IfNoValueTF{#1}{\varphi_\ve}{\varphi^{(#1)}_\ve}%
}

\newcommand{\generalDomain}{D}              %
\newcommand{\domain}{\Omega}                %
\newcommand{\cyl}{(0,T)\times\domain}        %
\newcommand{\cylgen}{(0,T)\times\generalDomain}  %
\newcommand{\cylpos}{(0,T]\times\overline{\domain}}  %
\newcommand{\cylcl}{[0,T]\times\overline{\domain}}        %
\newcommand{\cyllatcl}{[0,T]\times\partial\domain}        %
\newcommand{\cyllat}{(0,T)\times\partial\domain}  %
\NewDocumentCommand{\Kop}{ O{\rho} O{} }{%
    \ifstrempty{#2}{%
        \mathcal{K}[#1]%
    }{%
        \mathcal{K}_{#2}[#1]%
    }%
}
\NewDocumentCommand{\Kope}{ O{\rho^\ve} O{} }{%
    \ifstrempty{#2}{%
        \mathcal{K}^\ve[#1]%
    }{%
        \mathcal{K}^\ve_{#2}[#1]%
    }%
}

\newcommand{\freeEnergy}{\mathcal{F}}
\newcommand{\freeEnergyBound}{\overline{\freeEnergy}} %
\newcommand{\secondMoment}{\mathcal{M}_2} %
\newcommand{\momentBound}{\overline{\mathcal{M}}_2} %
\newcommand{\normal}{\nu}
\NewDocumentCommand{\Wass}{ O{2} }{W_{#1}}

\newcommand{\probs}{\mathcal{P}}

\newcommand{\cpar}[1]{C^{#1}_{\mathrm{par}}}

\newcommand{\velocity}{\mathcal{V}}

\title{Existence of weak solutions to aggregation--diffusion equations under general assumptions on the potentials}
\author{Iwona Chlebicka\thanks{University of Warsaw, Banacha 2, 02-097 Warsaw, Poland. Emails: \href{mailto:i.chlebicka@mimuw.edu.pl}{\nolinkurl{i.chlebicka@mimuw.edu.pl}} (I.~Chlebicka); \href{mailto:ww439108@students.mimuw.edu.pl}{\nolinkurl{ww439108@students.mimuw.edu.pl}} (W.~Wichrowski).}
    \and David G\'omez-Castro\thanks{Departamento de Matem\'aticas, Universidad Aut\'onoma de Madrid, Ciudad Universitaria de Cantoblanco, 28049 Madrid, Spain. Email: \href{mailto:david.gomezcastro@uam.es}{\nolinkurl{david.gomezcastro@uam.es}}.}\textsuperscript{\phantom{\textdagger},\,}\thanks{Instituto de Ciencias Matem\'aticas (ICMAT), CSIC, Nicol\'as Cabrera 13--15, 28049 Madrid, Spain.}
    \and Wiktor Wichrowski\footnotemark[1]}
\date{December 2026}

\begin{document}
\maketitle

\begin{abstract}
    We prove existence of global, mass-conserving weak solutions to aggregation--diffusion equations with possibly degenerate but non-singular nonlinear diffusion, in the whole space and on bounded convex domains with smooth boundary and a no-flux condition.
    The symmetric interaction kernel \(\kernel(x,y)\) may depend on the two positions separately.
    The internal energy is strictly convex, superlinear and satisfies a doubling condition.
    The potentials are locally Lipschitz with quadratic lower bounds and need be neither convex nor coercive.
    The external potential may grow arbitrarily fast, and the gradient of the interaction kernel satisfies a growth bound.
    The initial datum needs only finite free energy and finite second moment, and may be unbounded.

    \medskip\noindent
    \textbf{Keywords:} aggregation--diffusion equation, nonlinear diffusion, spatial interaction, weak solutions, existence of solutions.

    \noindent
    \textbf{MSC (2020):} 35K65, 35K55, 35R09, 35A01, 35D30, 35Q92.
\end{abstract}
\section{Introduction and main results}\label{sec:introduction}
We consider nonlinear aggregation--diffusion equations of the form
\begin{equation*}
    \partial_t \rho = \nabla \cdot \bigl[ \rho \nabla \bigl( U'(\rho) + V + \Kop[\rho] \bigr) \bigr],
    \label{eq:ade} \tag{ADE}
\end{equation*}
where \(U\) is a convex internal energy with non-singular, possibly degenerate, diffusion, \(V\) is the external potential, and \(\Kop\) is the interaction potential given by
\[
    \Kop[\rho](x)\coloneqq\int_{\R^d}\kernel(x,y)\rho(y)\dd{y},
\]
where the interaction kernel \(\kernel\colon\R^d\times\R^d\to\R\) is symmetric.
We prove existence of weak solutions to~\eqref{eq:ade} in the whole space \(\R^d\) for $d \ge 1$.

Equations of this type arise naturally as continuum descriptions of interacting particle systems~\cite{Oelschlager1990,GiacominLebowitz1997}.
The simplest instance is the heat equation, given by the entropy \(U(s)=s\log s\) without potentials $V$ and $\Kop$.
Adding a quadratic external potential gives the Fokker--Planck equation~\cite{JordanKinderlehrerOtto1998}, while replacing the entropy by a power \(U(s)=s^m/(m-1)\) gives the diffusion term \(\Delta\rho^m\), that is, the porous medium equation for \(m>1\) and the fast diffusion equation for \(0<m<1\)~\cite{Vazquez2007,Vazquez2006}.
Interactions are typically translation invariant, \(\kernel(x,y)=W(x-y)\) with \(W\) even.
With linear diffusion and an attractive Newtonian \(W\), this is the Patlak--Keller--Segel model of chemotaxis~\cite{Patlak1953,KellerSegel1970}, whose solutions can blow up in finite time~\cite{JagerLuckhaus1992,HerreroVelazquez1997}.
Nonlocal attraction balanced by degenerate diffusion is also a standard continuum model of biological aggregation~\cite{TopazBertozziLewis2006}.
The modern analysis of these equations was shaped by the granular-media models studied by Carrillo, McCann and Villani~\cite{Carrillo2003,CarrilloMcCannVillani2006} and by the Wasserstein gradient-flow theory, which grew out of the displacement convexity of McCann~\cite{McCann1997} and the work of Jordan, Kinderlehrer and Otto~\cite{JordanKinderlehrerOtto1998,Otto2001} and was developed by Ambrosio, Gigli and Savar\'e~\cite{AmbrosioGigliSavare2008}.

The Cauchy problem for the porous medium equation in \(\R^d\) is well posed for nonnegative data in \(L^1(\R^d)\)~\cite{Vazquez2007}.
For more general degenerate diffusions, the classical existence theory goes back to Alt and Luckhaus~\cite{AltLuckhaus1983}.
Adding a confining potential \(V\), still with \(\kernel=0\), Bertsch and Hilhorst studied degenerate diffusion~\cite{BertschHilhorst}, and Carrillo, J\"ungel, Markowich, Toscani and Unterreiter studied the large-time behaviour of nonlinear diffusion by entropy methods~\cite{CarrilloJungelMarkowichToscaniUnterreiter2001}.
For this drift--diffusion equation, Carrillo, G\'omez-Castro and V\'azquez showed that mass can concentrate as \(t\to\infty\)~\cite{CarrilloGCVazquez2022JMPA}.

With a convolution kernel \(W\), well-posedness for aggregation equations with degenerate diffusion, bounded data and no external potential was obtained in bounded convex domains and in \(\R^d\), \(d\ge3\)~\cite{BertozziSlepcev2010}, and extended to singular kernels of Patlak--Keller--Segel type in~\cite{BedrossianRodriguezBertozzi2011}.
For linear diffusion, under additional hypotheses on \(W\) and the datum, existence via Duhamel's formula and Gaussian large-time behaviour can be found in~\cite{CarrilloGCYaoZeng2023,KarchSoga2026}.
Merely bounded kernels were treated in~\cite{CarrilloSalmaniwSkrzeczkowski2026}.
Also for linear diffusion, Karch, Krawczyk and Lanar obtain global solutions for nonnegative data in \(L^1\cap L^\infty\) and kernels behaving like \(\abs{x}^k\), \(0<k<2\), near the origin~\cite[Proposition~3.1]{KarchKrawczykLanar2026}.
Related whole-space results concern nonlinear mobilities~\cite{CarrilloFJGC2025SIMA,FernandezJimenez2026}.
For the symmetry of stationary states and long-time behaviour, see~\cite{CarrilloHittmeirVolzoneYao2019}.

Since \eqref{eq:ade} is formally the Wasserstein gradient flow of the free energy \(\freeEnergy\) in~\eqref{eq:free-energy}, existence can also be obtained through the minimising-movement scheme~\cite{JordanKinderlehrerOtto1998,Otto2001,AmbrosioGigliSavare2008,Santambrogio2015}, which can be combined with splitting for nonlocal drifts that are not gradients~\cite{CarlierLaborde2017}.
The theorem giving uniqueness and \(W_2\)-stability~\cite[Theorem~11.2.8]{AmbrosioGigliSavare2008} assumes McCann's condition~\cite{McCann1997} on \(U\), namely that \(s\mapsto s^dU(s^{-d})\) be convex and non-increasing, a \(\lambda\)-convex \(V\) and a convex interaction.
Mean-field limits of interacting particle systems give another route~\cite{Oelschlager1990,GiacominLebowitz1997,Philipowski2007,FigalliPhilipowski2008,CattiauxGuillinMalrieu2008}.
Without diffusion the theory is very different from ours, and we only mention kernels that are Lipschitz but not \(C^1\)~\cite{CarrilloDiFrancescoFigalliLaurentSlepcev2011} and nonlocal pressures \((-\Delta)^{-s}\rho\) with \(s\in(0,1)\)~\cite{StanTesoVazquez2019} and \(s=1\)~\cite{SerfatyVazquez2014,CarrilloGCVazquez2022AIHP,CarrilloGCVazquez2022ANA}.
Surveys of the theory include~\cite{CarrilloCraigYao2019,GCbegginers2024,Bailo+Carrillo+GC2026ICIAM}.

Before stating the whole-space existence theorem, we define the pressure, velocity and free energy.
For a convex internal energy \(U\) with \(U(0)=0\), continuous at \(0\) and \(C^2\) on \((0,\infty)\), the pressure is
\begin{equation}\label{eq:pressure-law}
    P(s)\coloneqq\int_0^s \tau U''(\tau)\dd{\tau}=sU'(s)-U(s)\quad\text{for }s>0,
    \qquad P(0)\coloneqq0.
\end{equation}
The equality follows by integration by parts, using \(0\le sU'(s)-U(s)\le U(2s)-2U(s)\to0\) as \(s\downarrow0\) by convexity and continuity of \(U\).
For a density curve \(t\mapsto\rho_t\), at times when \(P(\rho_t)\in W^{1,1}_{\mathrm{loc}}(\R^d)\) and the drift gradient exists, define the velocity field by
\begin{equation}\label{eq:velocity}
    \velocity_t\coloneqq-\frac{\nabla P(\rho_t)}{\rho_t}-\nabla\bigl(V+\Kop[\rho_t]\bigr)
    \quad\text{on }\{\rho_t>0\},
    \qquad \velocity_t\coloneqq0 \quad\text{on }\{\rho_t=0\}.
\end{equation}
The free energy of a density \(\varrho\) on \(\R^d\) is
\begin{equation}\label{eq:free-energy}
    \freeEnergy(\varrho)
    \coloneqq \int_{\R^d} U(\varrho)\dd{x}
    + \int_{\R^d} V\varrho\dd{x}
    + \frac12\iint_{\R^d\times\R^d}\kernel(x,y)\varrho(x)\varrho(y)\dd{x}\dd{y}.
\end{equation}

\begin{theorem}[Existence in \(\R^d\)]
    \label{thm:main_existence_Rd}
    Assume $d \ge 1$ and the following:
\begin{enumerate}[\assumlabel{A}]
    \setcounter{enumi}{-1}
    \item\label{itm:datum-B}
          Initial datum: \(\rho_0 \in L^1(\R^d ) \cap \probs(\R^d)\) with finite second moment
          \[
              \int_{\R^d} \abs{x}^2 \rho_0(x)\dd x < +\infty,
          \]
          and finite free energy \(\freeEnergy(\rho_0)<+\infty\), with \(\freeEnergy\) given by~\eqref{eq:free-energy}.

    \item\label{itm:Ubasic-B} Convexity and non-singular diffusion:
          \(U\colon[0,\infty)\to\R\) is strictly convex, belongs to \(C([0,\infty))\cap C^2((0,\infty))\), and satisfies \(U(0)=0\).
          The diffusion coefficient \(P'(s) = s U''(s)\) extends continuously to \(s=0\).

    \item\label{itm:doubling-B}
          Doubling condition: there exist constants \(C_U>0\) and \(w_0 > 0\) such that for all \(z,w \geq w_0\),
          \[
              U(z+w) \leq C_U\bigl(1 + U(z) + U(w)\bigr).
          \]

    \item\label{itm:Ulower-B} Superlinear growth at infinity:
          \begin{equation}\label{eq:superlinear-B}
              \lim_{s\to\infty}\frac{U(s)}{s} = +\infty.
          \end{equation}
    \item\label{itm:struct-B} Basic structural properties of \(V:\R^d \to \R\) and \(\kernel:\R^d \times \R^d \to \R\):
          \begin{enumerate}
              \item Symmetry: the interaction kernel is symmetric, \(\kernel(x,y)=\kernel(y,x)\) for all \(x,y \in \R^d\).
              \item Regularity: \(V\) and \(\kernel\) are locally Lipschitz, that is, \(V \in W^{1,\infty}_{\mathrm{loc}}(\R^d)\) and \(\kernel \in W^{1,\infty}_{\mathrm{loc}}(\R^d \times \R^d)\).
          \end{enumerate}

    \item\label{itm:conf-B} Quadratic lower bounds:
          there exist constants \(c_V, c_\kernel \geq 0\) such that for all \(x, y \in \R^d\),
          \begin{align}
              V(x)         & \geq -c_V\bigl(1+\abs{x}^2\bigr), \label{eq:conf-V}                 \\
              \kernel(x,y) & \geq -c_\kernel\bigl(1+\abs{x}^2+\abs{y}^2\bigr). \label{eq:conf-K}
          \end{align}
    \item\label{itm:grad-growth-B}
          Gradient bound for the interaction kernel:
          there exist a constant \(\Lambda_K > 0\) and an exponent
          \(\gamma \in (0,1]\)
          such that, for a.e.\ \((x, y) \in \R^d\times\R^d\),
          \begin{equation}
              \abs{\nabla_x \kernel(x,y)} \leq \Lambda_K\, \left( 1 + \abs{\kernel(x,y)} + \abs{x}^2 + \abs{y}^2 \right)^{1-\gamma}. \label{eq:grad-growth-kernel}
          \end{equation}
\end{enumerate}

    Then there exists a weak solution \(\rho\) to \eqref{eq:ade} on \(\R^d\) with initial datum \(\rho_0\), in the sense of \Cref{def:weak_solution_Rd}.
    Moreover, \(\int_{\R^d}\rho_t\dd{x}=1\) for a.e.~\(t>0\), and \(P(\rho)\in L^1(0,T;W^{1,1}(B_r))\) for all \(r,T>0\).
    The velocity field~\eqref{eq:velocity} satisfies \(\int_0^T\!\int_{\R^d}\abs{\velocity_t}^2\rho_t\dd{x}\dd{t}<\infty\) for every \(T>0\).
\end{theorem}
Condition~\ref{itm:Ubasic-B} allows degenerate diffusion and rules out singular diffusion such as fast diffusion.
The assumptions of the theorem are illustrated in \Cref{ex:scope} below.

\paragraph{Bounded domains.}
We obtain \Cref{thm:main_existence_Rd} as the limit of the analogous result in bounded domains, which is of independent interest.
Let \(\domain\subset\R^d\) be a bounded convex domain with smooth boundary.
In \(\domain\), we consider \eqref{eq:ade} with the no-flux condition
\begin{equation*}
    \normal\cdot\bigl(\rho\nabla(U'(\rho) + V + \Kop[\rho])\bigr)=0 \qquad\text{on }\partial\domain,
    \label{eq:no-flux} \tag{NF}
\end{equation*}
where \(\normal\) is the outward unit normal and \(\Kop[\rho](x)=\int_\domain\kernel(x,y)\rho(y)\dd{y}\).

We say that~\ref{itm:datum-B}--\ref{itm:grad-growth-B} hold in \(\domain\) if they hold with \(\R^d\) replaced by \(\domain\), with \(V\) and \(\kernel\) Lipschitz in \(\domain\) and \(\domain\times\domain\) in~\ref{itm:struct-B}.
In \(\domain\), conditions~\ref{itm:conf-B} and~\ref{itm:grad-growth-B} follow from~\ref{itm:struct-B}.

\begin{theorem}[Existence in bounded domains]
    \label{thm:main_existence_bounded}
    Let $d \ge 1$ and \(\domain\subset\R^d\) be a bounded convex domain with smooth boundary.
    Assume~\ref{itm:datum-B}--\ref{itm:grad-growth-B} in \(\domain\).
    Then there exists a weak solution \(\rho\) to~\eqref{eq:ade} in \(\domain\) with the no-flux condition~\eqref{eq:no-flux} and initial datum \(\rho_0\), in the sense of \Cref{def:weak_solution_bounded}, such that for every \(T>0\), \(P(\rho)\in L^1(0,T;W^{1,1}(\domain))\) and \(\int_0^T\!
    \int_\domain\abs{\velocity}^2\rho\dd{x}\dd{t}<\infty\).
    Here the velocity is given by~\eqref{eq:velocity} with the interaction integral over \(\domain\).
    If, moreover, \(\rho_0\in L^\infty(\domain)\), the potentials satisfy
    \begin{equation}\label{eq:conf-bdry}
        \lim_{\delta\to0}\ \esssup_{\substack{(x,y)\in\domain\times\domain \\ \dist(x,\partial\domain)<\delta}}\nabla\dist(x,\partial\domain)\cdot\bigl(\nabla V(x)+\nabla_x\kernel(x,y)\bigr)\le0,
    \end{equation}
    and, for some \(\Lambda\ge0\),
    \begin{equation}\label{eq:laplacian-upper}
        \Delta V(x)+\Delta_x\kernel(x,y)\le\Lambda \qquad\text{in }\mathcal D'(\domain\times\domain),
    \end{equation}
    then this solution satisfies \(\rho_t\le\norm{\rho_0}_{L^\infty(\domain)}e^{\Lambda t}\) for a.e.~\(t\ge0\).
\end{theorem}

Condition~\eqref{eq:conf-bdry} asks that, near \(\partial\domain\), the combined transport velocity \(-\nabla(V+\Kop[\rho])\) have no outward component in the limit.
It is stated in a boundary layer because \(V\) and \(\kernel\) are only Lipschitz.
For \(V\in C^1(\overline\domain)\) and \(\kernel\in C^1(\overline\domain\times\overline\domain)\), since \(\nabla\dist(x,\partial\domain)=-\normal(x)\) on \(\partial\domain\), it reads
\[
    \normal(x)\cdot\bigl(\nabla V(x)+\nabla_x\kernel(x,y)\bigr)\ge0 \qquad\text{for all }x\in\partial\domain,\ y\in\overline\domain.
\]
The additional hypothesis~\eqref{eq:laplacian-upper} holds for potentials in \(W^{2,\infty}\) and is used {to control the $L^\infty$ norm of $\rho_t$}.
With \(V\equiv0\), condition~\eqref{eq:laplacian-upper} for example holds for \(\kernel(x,y)=-\abs{x-y}\) and fails for \(\kernel(x,y)=\abs{x-y}\).

\begin{remark}[The \(L^\infty\) bound for an outward drift]\label{rem:bounded-outward-drift}
    On \(\domain=(-1,1)\), consider
    \[
        \partial_t\rho=\partial_x\bigl(\partial_x(\rho^2)+\rho\bigr),
        \qquad
        \partial_x(\rho^2)+\rho=0\quad\text{at }x=\pm1,
    \]
    which is~\eqref{eq:ade} with~\eqref{eq:no-flux} for \(U(s)=s^2\), \(V(x)=x\) and \(\kernel=0\).
    The drift \(-V'=-1\) pushes mass against the left endpoint, where \(\normal\cdot\nabla V=-1<0\), so the potential violates~\eqref{eq:conf-bdry}, while \(\Delta V=0\), so~\eqref{eq:laplacian-upper} holds with \(\Lambda=0\).
    The mass piles up at the wall: \(\rho_\infty(x)=\tfrac12(1-x)\) is a stationary solution, since \(\partial_x(\rho_\infty^2)+\rho_\infty=\rho_\infty(2\rho_\infty'+1)=0\), and its maximum \(\rho_\infty(-1)=1\) is twice its average.
    For this potential, the estimate \(\rho_t\le\norm{\rho_0}_{L^\infty(\domain)}e^{\Lambda t}\) fails for constant initial data.
    For \(\rho_0=\tfrac12\), the estimate would give \(\rho_t\le\tfrac12\) for a.e.~\(t\).
    Since \(\domain\) has length \(2\), unit mass forces \(\rho=\tfrac12\) a.e.
    Fix \(T>0\) and a nonzero, non-negative \(\eta\in C_c^\infty((0,T))\).
    Testing~\eqref{eq:weak-form-bounded} with \(\varphi(t,x)=\eta(t)\sin(\pi x/2)\) then gives \(0=-\int_0^T\eta(t)\dd{t}<0\).
    This is the example of~\cite[Remark~4.14]{GCbegginers2024} with diffusion added.
    Without diffusion, mass reaching \(x=-1\) accumulates at the boundary, so a global mass-conserving solution cannot remain an \(L^1(-1,1)\)
    density.
\end{remark}

\paragraph{Previous results.}
Carrillo, McCann and Villani state existence of weak solutions satisfying an energy--dissipation inequality for~\eqref{eq:ade} with convolution kernels~\cite[Proposition~2.1]{Carrillo2003} and sketch the proof in their Appendix~A, using Schauder's fixed-point theorem, an \(L^\infty\) supersolution, and the regularity theory of DiBenedetto~\cite{DiBenedetto1983}.
They take nonnegative \(V\) and \(W\) in \(W^{2,\infty}_{\mathrm{loc}}\) with polynomial growth, a datum with a moment of order depending on the potentials and, for nonlinear diffusion, a strictly convex \(V\), a radial \(W\) and a bounded datum.
Wodnicki~\cite{Wodnicki2026} recently solved~\eqref{eq:ade} for porous medium diffusion and semiconvex potentials through the McKean--Vlasov equation.
Plazotta and Zinsl use Wasserstein minimising movements to obtain global weak solutions on \(\R^d\) for diffusion \(\Delta(\rho^m)\), \(m\ge1\), and symmetric, time-periodic two-point kernels, including the time-independent case~\cite[Theorem~1.9(a)]{PlazottaZinsl2016}.
They assume \(C^2\) spatial regularity and subquadratic growth of \(\nabla_x W_t(x,y)\) in \(y\), locally uniformly in \(x\), while \(W_t\), \(\partial_t W_t\) and \(\Delta_x W_t\) satisfy at-most-quadratic bounds~\cite[Assumption~1.8]{PlazottaZinsl2016}.
They also show that high-frequency limits solve the equation with the time-averaged kernel~\cite[Theorem~1.9(b)]{PlazottaZinsl2016}.
Craig and Topalo\u{g}lu use Wasserstein gradient-flow methods to prove existence in the diffusion-dominated regime for finite-energy initial data with porous-medium diffusion $m$ large enough and convolution interactions.
Their hypotheses allow certain singular attractive and repulsive--attractive power-law kernels~\cite[Theorem~1.7 and Remark~1.8]{CraigTopaloglu2020}.

\begin{figure}[htb]
    \centering
    \begin{subfigure}[t]{0.49\textwidth}
        \centering
        \includestandalone[mode=image]{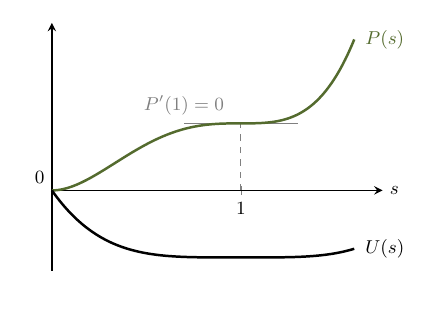}
        \caption{\(U(s)=(s-1)^4-1\) and its pressure \(P\).
            Here \(U<0\) on \((0,2)\), and \(P'(1)=0<P(1)=1\), so McCann's condition fails for \(d\ge2\).
        }
        \label{fig:u-prop}
    \end{subfigure}\hfill
    \begin{subfigure}[t]{0.49\textwidth}
        \centering
        \includestandalone[mode=image]{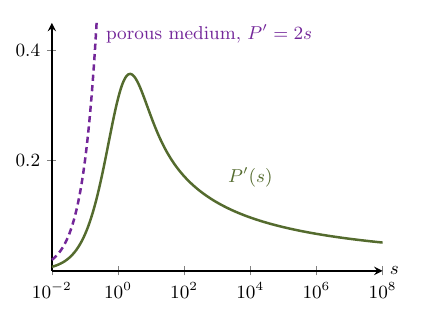}
        \caption{The diffusion coefficients \(P'\) of \(U(s)=s\log\log(e+s)\) and of the porous medium \(U(s)=s^2\), on a logarithmic \(s\)-axis.}
        \label{fig:u-prop-intermediate}
    \end{subfigure}
    \caption{Internal energies covered by \Cref{thm:main_existence_Rd}.
    }
    \label{fig:internal-energy-examples}
\end{figure}

\paragraph{Novelty of our approach.} None of the results above covers our assumptions in general: \(U\) need not be a power nor satisfy McCann's condition (\Cref{fig:u-prop}), \(V\) and \(\kernel\) need only be locally Lipschitz and need not be semiconvex, no second derivatives of the potentials are controlled, \(V\) need not be coercive and has no upper growth restriction, \(\kernel\) need not be a convolution, and the initial datum need not be bounded.
For unbounded data there is no \(L^\infty\) bound uniform in the regularisation, so the regularity theory used in~\cite{Carrillo2003} is not available and compactness has to come from \(L^1\) estimates.
Without McCann's condition and semiconvexity, the free energy need not be \(\lambda\)-convex along Wasserstein geodesics, so the theorem of Ambrosio, Gigli and Savar\'e giving uniqueness and \(W_2\)-stability~\cite[Theorem~11.2.8]{AmbrosioGigliSavare2008} does not apply.
Since \(V\) need not be coercive, tightness cannot come from the energy.

Our a priori estimates in \Cref{sec:a-priori} use only the energy--dissipation inequality, with constants depending only on the assumptions, \(\freeEnergy(\rho_0)\) and the second moment of \(\rho_0\).
Since \(U\) and the potentials may be negative, the free energy controls each of its three parts only together with the second moment (\Cref{lem:FU-lower} and~\eqref{eq:potential-energy-bound}).
The second moment is bounded uniformly in the domain by absorbing the velocity with the dissipation (\ref{itm:bdd-M2}).
Unlike~\cite[Appendix~A]{Carrillo2003}, neither the gradients of the potentials nor the convexity of the domain enter, so the bound holds even for the non-coercive potential \(V(x)=-\abs{x}^2\), and only a second moment of \(\rho_0\) is needed.
The doubling condition~\ref{itm:doubling-B} bounds the pressure by the internal energy, which gives an \(L^1\) bound on \(P(\rho)\), linear in the second moment, for general \(U\) and not only for powers (\Cref{lem:pressure-L1}).
The growth bound~\ref{itm:grad-growth-B} controls the interaction drift \(\rho\nabla\Kop[\rho]\) in \(L^1\) and \(\nabla\Kop[\rho]\) in \(L^\infty_{\mathrm{loc}}\) by the interaction energy and the second moment (\Cref{lem:potential-gradient-bound,lem:K-field-local-bound}), without second derivatives of \(\kernel\).
With the dissipation, these give \(\nabla P(\rho)\in L^1_{\mathrm{loc}}\) (\Cref{lem:nabla-P-L1}).
Together with equi-integrability, the pressure-gradient bound and the integrated form of the continuity equation give strong \(L^1\) compactness on bounded domains and locally in \(\R^d\) (\Cref{lem:compactness}), without \(L^\infty\) bounds, regularity theory or geodesic convexity.
In \(\R^d\), the second-moment bound makes this convergence global (\Cref{lem:Rd-precompactness}).

\begin{figure}[b]
    \centering
    \includestandalone[mode=image]{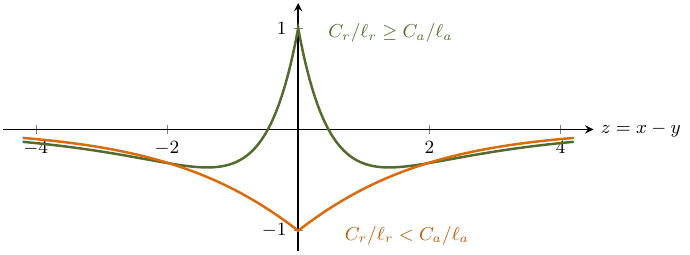}
    \caption{The Morse kernel, covered by \Cref{thm:main_existence_Rd}, as a function of \(z=x-y\): repulsive at contact, with a peak at \(z=0\) (green), and attractive at contact, with a minimum at \(z=0\) (orange).
        With \(V=0\), only the green kernel satisfies~\eqref{eq:laplacian-upper} in \Cref{thm:main_existence_bounded}.
    }
    \label{fig:morse-kernel}
\end{figure}

\begin{example}[Scope of \Cref{thm:main_existence_Rd}]\label{ex:scope}
    The following choices are admissible in \Cref{thm:main_existence_Rd}.
    \begin{enumerate}[(a)]
        \item \emph{Diffusion.}
              The entropy \(U(s)=s\log s\), the porous medium energies \(U(s)=s^m/(m-1)\), \(m>1\), and their sums satisfy~\ref{itm:Ubasic-B}--\ref{itm:Ulower-B}.
              The internal energy may be negative near zero and violate McCann's condition, as in \Cref{fig:u-prop}, or barely superlinear, as \(U(s)=s\log\log(e+s)\) in \Cref{fig:u-prop-intermediate}.
        \item \emph{Non-coercive potentials.}
              The potential \(V(x)=-\abs{x}^2\) satisfies~\eqref{eq:conf-V}.
              For the drift alone, its characteristics \(X(t)=e^{2t}X(0)\) are global.
              For \(V(x)=-\abs{x}^p\) with \(p>2\), which violates~\eqref{eq:conf-V}, every characteristic starting away from the origin escapes to infinity in finite time.
        \item \emph{Locally Lipschitz potentials.}
              The potentials \(V(x)=\abs{x}^p\) and \(\kernel(x,y)=\abs{x-y}^p\) for $p \ge 1$, and the Morse kernel \(\kernel(x,y)=C_re^{-\abs{x-y}/\ell_r}-C_ae^{-\abs{x-y}/\ell_a}\) of \Cref{fig:morse-kernel}, are admissible: the potentials need only be locally Lipschitz, and their second derivatives may be unbounded.
              Swarming models use the Morse kernel to represent short-range repulsion and long-range attraction in particle systems~\cite{DOrsognaEtAl2006} and in continuum descriptions of swarm dynamics and equilibria~\cite{LeverentzTopazBernoff2009,BernoffTopaz2011}.
        \item \emph{Heterogeneous kernels.}
              The kernel \(\kernel(x,y)=a(x)W(x-y)a(y)\), with \(a\) bounded and Lipschitz and \(W\) even, bounded and Lipschitz, is admissible and need not be of convolution type (see the discussion of heterogeneous interactions below).
        \item \emph{Unbounded data.}
              For \(U(s)=s^2\) and \(0<a<d/2\), the datum \(\rho_0=c_a\abs{x}^{-a}\ind_{B_1}\), with \(c_a\) normalising its mass, is unbounded but has finite free energy and finite second moment, as~\ref{itm:datum-B} requires.
    \end{enumerate}
    The internal energies and the Morse kernel above are plotted in \Cref{fig:internal-energy-examples,fig:morse-kernel}.
\end{example}


\begin{remark}[Heterogeneous interactions]
    The role of a general symmetric kernel is illustrated by models in heterogeneous environments.
    Continuum models of cell adhesion and animal movement lead to nonlocal aggregation--diffusion equations~\cite{PainterHillenPotts2024}.
    In the quadratic-diffusion model of Potts~\cite{Potts2025}, individuals respond to a resource field \(A\) and attract one another through a convolution kernel.
    Taking \(U(s)=Ds^2/2\), \(V=-A\) and \(\kernel(x,y)=-\chi\phi(x-y)\), with \(D,\chi>0\), gives the whole-space version of this model.
    In every dimension, \Cref{thm:main_existence_Rd} gives a weak solution for any locally Lipschitz \(0\le A(x)\le c(1+\abs{x}^2)\), any Lipschitz symmetric probability density \(\phi\), and any initial probability density in \(L^2\) with finite second moment.
    The pair interaction itself may also vary across the landscape: in the product kernel above, a nonconstant weight \(a\) can give different interaction energies to pairs with the same displacement.
    General kernels \(\kernel(x,y)\) in heterogeneous environments were considered without diffusion, including domains with boundaries, in~\cite{WuSlepcev2015} and with diffusion in~\cite{BedrossianRodriguez2014}.
    Plazotta and Zinsl also study diffusion with symmetric two-point interactions that can vary periodically in time~\cite[Theorem~1.9]{PlazottaZinsl2016}.

    On bounded domains, the treatment of interactions near the boundary is a modelling choice~\cite{PainterHillenPotts2024}.
    For a convolution kernel, integrating over \(\domain\) amounts to extending the density by zero.
    Carrillo, Fern\'andez-Jim\'enez and G\'omez-Castro~\cite{Carrillo+Fernandez-Jimenez+GC2024JDE} use a product kernel with a cut-off weight on balls (see also~\cite{GC2025FV}).
    Their construction imposes vanishing normal components for the external and interaction forces separately (see also~\cite[(2.7) and Remark~4.3]{GCbegginers2024}).
    Existence in \Cref{thm:main_existence_bounded} requires no condition on the normal components, and condition~\eqref{eq:conf-bdry}, used only for the \(L^\infty\) bound, allows an inward external force to compensate for an outward interaction force.
\end{remark}

\paragraph{Structure of the paper.}
In \Cref{sec:a-priori}, we derive the a priori estimates described above from the energy--dissipation inequality.

In \Cref{sec:bounded-domain}, we prove \Cref{thm:main_existence_bounded}.
After recalling the classical theory for a prescribed drift (\Cref{sec:local}), we make the diffusion non-degenerate and the data smooth, and obtain a classical solution by Banach's fixed-point theorem applied to the frozen interaction drift (\Cref{sec:approximation,sec:existence-approx}).
A correction added to \(V\) in a boundary layer gives a sign condition on the normal component of the regularised drift at the boundary~\eqref{eq:boundary-sign}, which gives an \(L^\infty\) bound for the regularised problems (\Cref{lem:bounds}).
As this bound is not uniform for unbounded data, compactness in \Cref{sec:bounded} rests on the \(L^1\) estimates and the Riesz--Fr\'echet--Kolmogorov theorem.

In \Cref{sec:whole-space}, we prove \Cref{thm:main_existence_Rd} by approximation with balls \(B_R\) (see, e.g.,~\cite{BedrossianRodriguezBertozzi2011,FernandezJimenez2026}).
We truncate the datum to \(B_R\).
By~\ref{itm:doubling-B}, the initial free energy stays bounded, so the estimates are uniform in \(R\).
The second moment gives tightness, as in~\cite[Appendix~A.1]{Carrillo2003} and~\cite[Theorem~4.7]{Wodnicki2026}, and the condition \(\gamma>0\) in~\eqref{eq:grad-growth-kernel} makes the far-field contribution to the interaction flux vanish as \(R\to\infty\) (\Cref{sec:proof-main}).
At \(\gamma=0\) this contribution can persist (\Cref{rem:gamma-zero}), and whether existence still holds at this endpoint remains open.
Under the additional subquadratic lower bounds~\eqref{eq:subquadratic} on \(V\) and \(\kernel\), the energy--dissipation inequality holds for the constructed whole-space solution (\Cref{sec:Rd-EDI}).

\section{A priori estimates}\label{sec:a-priori}

We collect the estimates on solutions of~\eqref{eq:ade} used in the existence proof.
Unless stated otherwise, \(\generalDomain\subseteq\R^d\) is either a bounded domain \(\domain\) or \(\R^d\), and~\ref{itm:datum-B}--\ref{itm:grad-growth-B} hold in \(\generalDomain\).
The free energy \(\freeEnergy\) is given by~\eqref{eq:free-energy} with integrals over \(\generalDomain\).
The pressure in~\eqref{eq:pressure-law} is non-negative and strictly increasing, since \(U''\ge0\) and strict convexity rules out \(U''\) vanishing on any interval.
Along a curve \(t\mapsto\rho_t\) with \(P(\rho_t)\in W^{1,1}_{\mathrm{loc}}\), we use the velocity defined in~\eqref{eq:velocity}, with the interaction integral over \(\generalDomain\).
For classical positive solutions, \(\nabla P(\rho)/\rho=\nabla U'(\rho)\).
The weak gradient of a Sobolev function vanishes a.e.\ on each level set.
Applying this to \(P(\rho_t)\) at level \(P(0)=0\) gives \(\nabla P(\rho_t)=0\) a.e.~on \(\{\rho_t=0\}\), so \(\rho\velocity=-\bigl(\nabla P(\rho)+\rho\nabla(V+\Kop[\rho])\bigr)\) and~\eqref{eq:ade} can be understood as the transport equation
\[\partial_t\rho+\nabla\cdot(\rho\velocity)=0.\]
On a bounded domain \(\domain\) with the no-flux condition, we use it in the integrated form
\begin{equation}\label{eq:integrated-form-CE}
    \int_\domain\varphi\rho_{t_2}\dd{x}-\int_\domain\varphi\rho_{t_1}\dd{x}
    =\int_{t_1}^{t_2}\!\!\int_\domain\nabla\varphi\cdot\velocity_t\rho_t\dd{x}\dd{t}
    \qquad\text{for all }\varphi\in C^1(\overline\domain),\ 0\le t_1\le t_2\le T.
\end{equation}
We impose no additional conditions on the trace of \(\varphi\), and this is the natural weak formulation of the no-flux problem.
We write \(\secondMoment(\varrho)\coloneqq\int\abs{x}^2\varrho\dd{x}\) for the second moment and \(U^\pm\coloneqq\max\{\pm U,0\}\).

Throughout, \(\omega\), with or without subscripts, denotes a modulus of continuity, that is, a non-decreasing function \(\omega\colon[0,\infty)\to[0,\infty)\) with \(\omega(r)\to0\) as \(r\to0^+\).

\subsection{Energy--dissipation inequality}

Along classical, strictly positive solutions the chain rule and an integration by parts give the energy--dissipation identity \(\frac{\dd}{\dd{t}}\freeEnergy(\rho_t)=-\int_\generalDomain\abs{\velocity_t}^2\rho_t\dd{x}\).
For a density \(\varrho\) and a field \(v\), we call \(\int_0^t\!\int_\generalDomain\abs{v_s}^2\varrho_s\dd{x}\dd{s}\) the dissipation on \((0,t)\).
Our solutions are limits of such, with strong convergence of the densities but only distributional convergence of the momenta, so we need the inequality to be stable under this mixed convergence.

\begin{lemma}[Momentum convergence]\label{lem:momentum-convergence}
    Fix \(T>0\) and an open set \(\generalDomain\subseteq\R^d\), and write \(Q=\cylgen\).
    Suppose the non-negative densities, \(\varrho^n\), and measurable fields, \(v^n\), satisfy
    \[
        \varrho^n\to\varrho \quad\text{strongly in }L^1(Q), \qquad \varrho^n v^n \text{ converges in }\mathcal D'(Q;\R^d), \qquad \sup_n\int_Q\abs{v^n}^2\varrho^n\dd{x}\dd{t}<\infty.
    \]
    Then there is a measurable field \(v\) with \(\sqrt{\varrho}\,v\in L^2(Q;\R^d)\) such that \(\varrho^n v^n\weakconv\varrho v\) weakly in \(L^1(Q;\R^d)\).
    For every \(t\in[0,T]\),
    \[
        \int_0^t\!
        \int_\generalDomain\abs{v_s}^2\varrho_s\dd{x}\dd{s}
        \le\liminf_{n\to\infty}\int_0^t\!\int_\generalDomain\abs{v_s^n}^2\varrho_s^n\dd{x}\dd{s}.
    \]
\end{lemma}
\begin{proof}
    Strong \(L^1\) convergence gives \(\sqrt{\varrho^n}\to\sqrt{\varrho}\) in \(L^2(Q)\).
    Since \(\sqrt{\varrho^n}v^n\) is bounded in \(L^2(Q;\R^d)\), every subsequence has a further subsequence along which \(\sqrt{\varrho^n}v^n\weakconv q\) weakly in \(L^2\).
    Testing the products \(\varrho^n v^n=\sqrt{\varrho^n}\,(\sqrt{\varrho^n}v^n)\) against bounded fields gives weak \(L^1\) convergence to \(\sqrt{\varrho}\,q\) along that further subsequence.
    Hence the distributional limit \(f\) of \(\varrho^n v^n\) equals \(\sqrt{\varrho}\,q\), so the entire flux sequence converges weakly in \(L^1\) to~\(f\).

    Set \(v=f/\varrho\) on \(\{\varrho>0\}\) and \(v=0\) elsewhere.
    For each fixed \(t\), take a subsequence realizing the liminf of the dissipation on \((0,t)\), then a further subsequence with weak limit \(q\) as above.
    Since \(\sqrt{\varrho}\,v=q\) on \(\{\varrho>0\}\), weak lower semicontinuity of the squared \(L^2\) norm on \((0,t)\times\generalDomain\) gives the dissipation bound.
    Taking \(t=T\) gives the claimed integrability of \(v\).
\end{proof}
\begin{remark}\label{rem:momentum-limit}
    Despite the notation, \(v\) need not be the limit of \(v^n\) in any \(L^p\) space, not even weakly: only the momenta \(\varrho^nv^n\) converge.
\end{remark}
Let us now provide a control of $\rho^n |v^n|^2$ from the dissipation of the free energy.
\begin{corollary}[Stability of the energy--dissipation inequality]\label{cor:EDI-stability}
    Under the assumptions of \Cref{lem:momentum-convergence}, write \(\varrho v\) for the limit momentum.
    Suppose the energy functionals \(\freeEnergy^n,\freeEnergy\), valued in \(\R\cup\{+\infty\}\), and the given densities \(\varrho_0^n,\varrho_0\) on \(\generalDomain\) satisfy the following conditions.
    \begin{enumassumption}
        \item For each \(n\) and almost every \(t\in(0,T)\), the
        energy--dissipation inequality
        holds
        \[
            \freeEnergy^n(\varrho^n_t)+\int_0^t\!\int_\generalDomain\abs{v_s^n}^2\varrho_s^n\dd{x}\dd{s}\le\freeEnergy^n(\varrho_0^n).
        \]
        \item The \emph{energy lower bound} \(\freeEnergy(\varrho_t)\le\liminf_{n\to\infty}\freeEnergy^n(\varrho_t^n)\) holds for almost every \(t\in(0,T)\).
        \item The \emph{initial energy bound} \(\limsup_{n\to\infty}\freeEnergy^n(\varrho_0^n)\le\freeEnergy(\varrho_0)<\infty\) holds.
    \end{enumassumption}
    Then
    \begin{equation}\label{eq:EDI-limit}
        \freeEnergy(\varrho_t)+\int_0^t\!\int_\generalDomain\abs{v_s}^2\varrho_s\dd{x}\dd{s}
        \le\freeEnergy(\varrho_0)
        \qquad\text{for a.e. }t\in(0,T).
    \end{equation}
\end{corollary}
\begin{proof}
    Fix \(t\) where the energy--dissipation inequalities hold for all \(n\) and the energy lower bound holds.
    The latter rules out a liminf of \(-\infty\) for the energies.
    Adding it to the dissipation bound from \Cref{lem:momentum-convergence} bounds the left-hand side of~\eqref{eq:EDI-limit} by the liminf of the approximate energy plus dissipation.
    By the energy--dissipation inequalities and the initial energy bound, this liminf is at most \(\freeEnergy(\varrho_0)\).
\end{proof}
With \(\mu_n\coloneqq\varrho^n\dd{x}\dd{t}\) and \(\mu\coloneqq\varrho\dd{x}\dd{t}\), the dissipation estimate in \Cref{lem:momentum-convergence} is the lower semicontinuity of \(\int\abs{v^n}^2\dd\mu_n\) when \(\mu_n\to\mu\) and \(v^n\mu_n\to v\mu\) weakly, a special case of~\cite[Theorem~5.4.4(ii)]{AmbrosioGigliSavare2008}.
For a related lower semicontinuity result proved by duality, see~\cite[Lemma~3.9]{FernandezJimenez2026}.
In our application the limit momentum is identified as \(-\bigl(\nabla P(\rho)+\rho\nabla(V+\Kop[\rho])\bigr)\), so \(v=\velocity\) and~\eqref{eq:EDI-limit} gives both \(\freeEnergy(\rho_t)\le\freeEnergy(\rho_0)\) and a bound on the dissipation.

\subsection{Energy bounds}

The pressure estimates below need separate bounds on the internal and potential energies.
Since \(U\) may be negative near zero,
a bound on \(\freeEnergy\) alone controls neither \(\int U(\varrho)^+\) nor the potential energies.
\Cref{lem:FU-lower} bounds the negative part of \(U(\varrho)\) by the second moment, and hence the positive part by the free energy and the second moment.
We start with a pointwise bound.

\begin{lemma}[Pointwise bound on the negative part]\label{lem:U-neg-tail}
    Let \(U\) satisfy~\ref{itm:Ubasic-B} and set
    \begin{equation}\label{eq:U-structure-data}
        \mathtt m\coloneqq\sup_{s\in(0,1]}s\,U''(s)+\abs{U(1)}+\abs{U'(1)},
    \end{equation}
    which is finite since \(sU''=P'\) is continuous on \([0,1]\).
    Then
    \begin{equation}\label{eq:U-neg-weighted}
        U^-(s)\le4\mathtt m\,\bigl(1+\abs{x}\bigr)\bigl(e^{-\abs{x}}+s\bigr) \qquad\text{for all } s\ge0,\ x\in\R^d.
    \end{equation}
\end{lemma}
\begin{proof}
    For \(s>1\), convexity gives \(U(s)\ge U(1)+U'(1)(s-1)\ge-\mathtt ms\).
    For \(r\in(0,1]\), \(U''(r)\le\mathtt m/r\) gives \(U'(r)\ge U'(1)-\mathtt m\log(1/r)\), and integrating from \(0\), \(U^-(s)\le\mathtt m s\bigl(2+\log(1/s)\bigr)\) for \(s\le1\).
    If \(s\ge e^{-\abs{x}}\), then \(\log(1/s)\le\abs{x}\).
    Otherwise, since \(s\log(1/s)\) is increasing on \((0,1/e]\) and bounded by \(1/e\), we have \(s\log(1/s)\le(1+\abs{x})e^{-\abs{x}}\).
\end{proof}

\begin{lemma}[Bounds on the internal energy parts]\label{lem:FU-lower}
    Let \(U\) and \(\mathtt m\) be as in \Cref{lem:U-neg-tail}.
    There are \(\mathtt c_1,\mathtt c_2\ge0\), depending only on \(\mathtt m\) and \(d\), such that every \(\varrho\ge0\) with \(\norm{\varrho}_{L^1(\generalDomain)}\le1\) and \(\secondMoment(\varrho)<\infty\) satisfies
    \begin{equation}\label{eq:U-neg-bound}
        \int_\generalDomain U(\varrho)^-\dd{x}\le\mathtt c_1+\mathtt c_2\secondMoment(\varrho),
        \qquad
        \int_\generalDomain U(\varrho)^+\dd{x}\le\int_\generalDomain U(\varrho)\dd{x}+\mathtt c_1+\mathtt c_2\secondMoment(\varrho).
    \end{equation}
\end{lemma}
\begin{proof}
    Set
    \(s=\varrho(x)\) in~\eqref{eq:U-neg-weighted} and integrate.
    The term with \(e^{-\abs{x}}\)
    is bounded by \(\kappa_d\coloneqq\int_{\R^d}(1+\abs{x})e^{-\abs{x}}\dd{x}\), and \(1+\abs{x}\le\tfrac32+\tfrac12\abs{x}^2\) gives \(\int(1+\abs{x})\varrho\le\tfrac32+\tfrac12\secondMoment(\varrho)\).
    Hence the first bound holds with \(\mathtt c_1=4\mathtt m(\kappa_d+\tfrac32)\) and \(\mathtt c_2=2\mathtt m\), and the second follows from \(U^+=U+U^-\).
\end{proof}

The potentials carry no sign, but integrating~\eqref{eq:conf-V}--\eqref{eq:conf-K} gives,
\begin{equation}\label{eq:potential-negative-parts}
    \int_\generalDomain V^-\varrho\dd{x}+\frac12\iint_{\generalDomain\times\generalDomain}\kernel^-(x,y)\varrho(x)\varrho(y)\dd{x}\dd{y}\le (c_V + c_K)\bigl(1+\secondMoment(\varrho)\bigr)
\end{equation}
for every \(\varrho\ge0\) with \(\norm{\varrho}_{L^1}\le1\).
Together with \Cref{lem:FU-lower}, this controls each part of the free energy. Let us define
\[
    \bar{\mathtt c}_i\coloneqq\mathtt c_i+2(c_V + c_K) \quad i=1,2,
\]
where $\mathtt c_i$ are given in \Cref{lem:FU-lower}.
Then, we have that
\begin{equation}\label{eq:potential-energy-bound}
    \max\Bigl\{\int_\generalDomain\abs{V}\varrho\dd{x},\ \frac12\iint_{\generalDomain\times\generalDomain}\abs{\kernel(x,y)}\varrho(x)\varrho(y)\dd{x}\dd{y},\ \int_\generalDomain U(\varrho)^+\dd{x}\Bigr\}\le\freeEnergy(\varrho)+\bar{\mathtt c}_1+\bar{\mathtt c}_2\secondMoment(\varrho)
\end{equation}
and \(\freeEnergy(\varrho)\ge-\bar{\mathtt c}_1-\bar{\mathtt c}_2\secondMoment(\varrho)\) for every \(\varrho\ge0\) with \(\norm{\varrho}_{L^1}\le1\), \(\secondMoment(\varrho)<\infty\) and \(\freeEnergy(\varrho)<\infty\).
Indeed, the lower bound follows from~\eqref{eq:U-neg-bound} and~\eqref{eq:potential-negative-parts}.
For~\eqref{eq:potential-energy-bound}, write \(\freeEnergy=\freeEnergy_U+\freeEnergy_V+\freeEnergy_\kernel\), where \(\freeEnergy_U\), \(\freeEnergy_V\) and \(\freeEnergy_\kernel\) are the three integrals in~\eqref{eq:free-energy}, in this order.
For the first term, \(\abs{V}=V+2V^-\) gives \(\int\abs{V}\varrho=\freeEnergy(\varrho)-\freeEnergy_U(\varrho)-\freeEnergy_\kernel(\varrho)+2\int V^-\varrho\), and the other two terms are bounded in the same way.
\begin{remark}[The free energy is not lower semicontinuous]\label{rem:F-not-lsc}
    In \(\R^d\), \(\freeEnergy\) is not lower semicontinuous under \(L^1\) convergence with bounded second moments in general when \(V^-\) grows quadratically.
    For example, if \(\kernel=0\) and \(V(x)=-\abs{x}^2\) for large \(\abs{x}\), take a smooth, compactly supported probability density \(\varrho\).
    The densities \(\varrho_n\) obtained from \((1-\tfrac1n)\varrho\) by adding mass \(\tfrac1n\) spread uniformly over \(B_1(x_n)\), \(\abs{x_n}=\sqrt n\), converge to \(\varrho\) in \(L^1\) with \(\secondMoment(\varrho_n)\) bounded, while \(\freeEnergy(\varrho_n)\to\freeEnergy(\varrho)-1\).
    We therefore pass bounds to limits only through Fatou's lemma applied to \(U^+(\varrho(x))\), \(\abs{V(x)}\varrho(x)\), \(\abs{\kernel(x,y)}\varrho(x)\varrho(y)\) and \(\abs{x}^2\varrho(x)\).
\end{remark}
The bound on \(\iint\abs{\kernel(x,y)}\varrho(x)\varrho(y)\dd{x}\dd{y}\) controls \(\Kop[\varrho]\) only on average.
The gradient condition~\ref{itm:grad-growth-B} turns it into a local pointwise bound, which gives \(\nabla\Kop[\rho]\in L^\infty_{\mathrm{loc}}\) as required by the definition of weak solution, cf. \Cref{def:weak_solution_Rd}.

\begin{lemma}[Local bound on the interaction field]\label{lem:K-field-local-bound}
    Let \(\varrho\ge0\) be a density on \(\R^d\) with \(\norm{\varrho}_{L^1}=1\), \(\secondMoment(\varrho)\le\momentBound\) and \(\freeEnergy(\varrho)\le\freeEnergyBound\).
    Then for every \(r>0\)
    \[
        \sup_{x\in B_r}\abs[\big]{\Kop[\varrho](x)}+\esssup_{x\in B_r}\abs[\big]{\nabla\Kop[\varrho](x)}\le C\bigl(r,\momentBound,\freeEnergyBound\bigr),
    \]
    where \(C\) depends also on \(\Lambda_K\), \(c_V\), \(c_\kernel\), \(U\) and \(d\), but not on \(\varrho\).
    In particular, \(\nabla\Kop[\rho]\in L^\infty\bigl((0,T)\times B_r\bigr)\) for a curve satisfying these bounds at almost every time.
\end{lemma}
\begin{proof}
    Let \(k_\varrho(x)\coloneqq\int\abs{\kernel(x,y)}\varrho(y)\dd{y}\ge\abs{\Kop[\varrho](x)}\).
    By~\eqref{eq:potential-energy-bound}, \(\int k_\varrho\varrho\dd{x}\le C_{\mathrm{int}}\coloneqq2(\freeEnergyBound+\bar{\mathtt c}_1+\bar{\mathtt c}_2\momentBound)\).
    With \(r_*\coloneqq2(1+\momentBound^{1/2})\), Chebyshev's inequality gives \(\int_{\R^d\setminus B_{r_*}}\varrho<\tfrac14\) and \(\int_{\{k_\varrho>4(1+C_{\mathrm{int}})\}}\varrho<\tfrac14\), so there is \(x_0\in B_{r_*}\) with \(k_\varrho(x_0)\le4(1+C_{\mathrm{int}})\).
    Let \(x\in B_r\) and \(\bar r\coloneqq\max\{r,r_*\}\).
    For a.e.\ \(y\), \eqref{eq:grad-growth-kernel} gives \(\abs{\nabla_x\kernel(\cdot,y)}\le\Lambda_K\bigl(\abs{\kernel(\cdot,y)}+1+\bar r^2+\abs{y}^2\bigr)\) a.e.\ in \(B_{\bar r}\), so \(\log\bigl(\abs{\kernel(\cdot,y)}+1+\bar r^2+\abs{y}^2\bigr)\) is \(\Lambda_K\)-Lipschitz on the convex set \(B_{\bar r}\).
    Hence, first for a.e.\ \(y\) and then for every \(y\) by the continuity of \(\kernel\),
    \[
        \abs{\kernel(x,y)}\le e^{\Lambda_K(r+r_*)}\bigl(\abs{\kernel(x_0,y)}+1+\bar r^2+\abs{y}^2\bigr).
    \]
    Integrating against \(\varrho(y)\dd{y}\) gives \(k_\varrho(x)\le e^{\Lambda_K(r+r_*)}\bigl(4(1+C_{\mathrm{int}})+1+\bar r^2+\momentBound\bigr)\).
    The same bound on \(B_{r+1}\) and Fubini's theorem give \(\nabla\Kop[\varrho]=\int\nabla_x\kernel(\cdot,y)\varrho(y)\dd{y}\) weakly in \(B_r\), and~\eqref{eq:grad-growth-kernel} gives \(\abs{\nabla\Kop[\varrho](x)}\le\Lambda_K\bigl(1+k_\varrho(x)+r^2+\momentBound\bigr)\) for a.e.\ \(x\in B_r\).
\end{proof}

\subsection{\texorpdfstring{\(L^1\)}{L1} bound on the pressure}

The aim of this section is to bound \(P(\rho)\) in \(L^1\), linearly in the second moment and the free energy.
Recall that \(w_0>0\) is the threshold in~\ref{itm:doubling-B} above which the doubling condition \(U(z+w)\le C_U\bigl(1+U(z)+U(w)\bigr)\) holds.
By~\ref{itm:Ulower-B}, \(U\) is superlinear, so we may fix \(w_*\ge w_0\) with \(U\ge1\) on \([w_*,\infty)\).
Then, with \(C_P\coloneqq\max\{3C_U-2,1\}\),
\begin{equation}\label{eq:pressure-energy-comparison}
    P(s)\le C_P\,U(s)\qquad\text{for } s\ge w_*,
\end{equation}
since convexity and~\ref{itm:doubling-B} give \(U(s)+sU'(s)\le U(2s)\le C_U\bigl(1+2U(s)\bigr)\), hence \(P(s)\le C_U+(2C_U-2)U(s)\), and \(U(s)\ge1\).

\begin{lemma}[Pointwise bound on the pressure]\label{lem:pressure-pointwise}
    For all \(s\ge0\),
    \begin{equation}\label{eq:pressure-pointwise}
        P(s)\le[U'(w_*)]^+s+U^-(s)+C_P\,U^+(s).
    \end{equation}
\end{lemma}
\noindent
For \(s\le w_*\) this follows from \(U'(s)\le U'(w_*)\), and for \(s>w_*\) from~\eqref{eq:pressure-energy-comparison}.

\begin{lemma}[Pressure bound, linear in the second moment]\label{lem:pressure-L1}
    Let \(\mathtt c_1,\mathtt c_2\) be as in \Cref{lem:FU-lower}, and set
    \[
        \mathtt C_1\coloneqq[U'(w_*)]^++(1+C_P)\,\mathtt c_1, \qquad \mathtt C_2\coloneqq(1+C_P)\,\mathtt c_2.
    \]
    Then every \(\varrho\ge0\) with \(\norm{\varrho}_{L^1(\generalDomain)}\le1\) and \(\secondMoment(\varrho)<\infty\) satisfies
    \begin{equation}\label{eq:pressure-linear-M2}
        \int_\generalDomain P(\varrho)\dd{x}\le\mathtt C_1+\mathtt C_2\,\secondMoment(\varrho)+C_P\int_\generalDomain U(\varrho)\dd{x}.
    \end{equation}
\end{lemma}
\begin{proof}
    Integrate~\eqref{eq:pressure-pointwise} with \(s=\varrho(x)\): the first term gives at most \([U'(w_*)]^+\), and the other two are bounded by \Cref{lem:FU-lower}, so
    \[
        \int_\generalDomain P(\varrho)\dd{x}\le[U'(w_*)]^++\mathtt c_1+\mathtt c_2\secondMoment(\varrho)+C_P\Bigl(\int_\generalDomain U(\varrho)\dd{x}+\mathtt c_1+\mathtt c_2\secondMoment(\varrho)\Bigr).
        \qedhere
    \]
\end{proof}

\subsection{Moment and gradient estimates}

The pressure bound is linear in the second moment, so it closes only once the moment is controlled.
The moment bound in~\ref{itm:bdd-M2} is uniform in the domain, as needed for the approximation by balls.
Unlike~\cite[Appendix~A]{Carrillo2003}, our proof bounds the derivative of the moment by the dissipation, so the potentials enter only through the lower bound on \(\freeEnergy\).

\begin{lemma}[Potential gradient bound]\label{lem:potential-gradient-bound}
    Let \(\varrho\ge0\) satisfy \(\norm{\varrho_t}_{L^1(\generalDomain)}=1\), \(\freeEnergy(\varrho_t)\le\freeEnergyBound\) and \(\secondMoment(\varrho_t)\le\momentBound\) for almost every \(t\in[0,T]\), and let \(A\subseteq\generalDomain\) be measurable with \(\Lambda_A\coloneqq\esssup_A\abs{\nabla V}<\infty\).
    Then, with \(C_F\coloneqq\freeEnergyBound+\bar{\mathtt c}_1+\bar{\mathtt c}_2\momentBound\),
    \begin{equation}\label{eq:potential-gradient-bound}
        \int_0^T\!\!\int_A\abs[\big]{\nabla(V+\Kop[\varrho])}\varrho\dd{x}\dd{t}
        \le T\bigl[\Lambda_A+\Lambda_K(1+2C_F+2\momentBound)\bigr].
    \end{equation}
\end{lemma}
\begin{proof}
    The \(V\)-part is at most \(\Lambda_A\) at each time, as \(\norm{\varrho_t}_{L^1}\le1\).
    By~\eqref{eq:potential-energy-bound}, \(\iint\abs{\kernel(x,y)}\varrho_t(x)\varrho_t(y)\dd{x}\dd{y}\le2C_F\), so by~\eqref{eq:grad-growth-kernel}, whose right-hand side is at most \(\Lambda_K(1+\abs{\kernel(x,y)}+\abs{x}^2+\abs{y}^2)\),
    \[
        \int\abs{\nabla\Kop[\varrho_t]}\varrho_t\dd{x} \le\Lambda_K\iint\bigl(1+\abs{\kernel(x,y)}+\abs{x}^2+\abs{y}^2\bigr)\varrho_t(x)\varrho_t(y)\dd{x}\dd{y} \le\Lambda_K(1+2C_F+2\momentBound).
    \]
    Integrating in time gives~\eqref{eq:potential-gradient-bound}.
\end{proof}

With the second moment and the drift controlled, the energy--dissipation inequality bounds the pressure gradient.

\begin{lemma}[Pressure gradient in \texorpdfstring{\(L^1\)}{L1}]\label{lem:nabla-P-L1}
    Let \(t\mapsto\rho_t\) be a curve of non-negative densities with \(\norm{\rho_t}_{L^1(\generalDomain)}\le1\) and \(\secondMoment(\rho_t)\le\momentBound\) for almost every \(t\), and \(\freeEnergy(\rho_0)\le\freeEnergyBound\).
    Let \(A\subseteq\generalDomain\) be open and assume that \(P(\rho)\in L^1_{\mathrm{loc}}(\cylgen)\) and \(\rho\nabla(V+\Kop[\rho])\in L^1((0,T)\times A;\R^d)\).
    Suppose there is a field \(w\in L^2(\rho\dd{x}\dd{t};\R^d)\) satisfying the energy--dissipation inequality~\eqref{eq:EDI-limit} with \(v=w\) and
    \[
        \rho w=-\bigl(\nabla P(\rho)+\rho\nabla(V+\Kop[\rho])\bigr)
        \quad\text{in }\mathcal D'((0,T)\times A;\R^d).
    \]
    Then \(P(\rho)\in L^\infty(0,T;L^1(\generalDomain))\cap L^1(0,T;W^{1,1}(A))\) and
    \begin{equation}\label{eq:nabla-P-L1-bound}
        \int_0^T\!\!\int_A\abs{\nabla P(\rho)}\dd{x}\dd{t}
        \le T^{1/2}\bigl(\freeEnergyBound+\bar{\mathtt c}_1+\bar{\mathtt c}_2\momentBound\bigr)^{1/2}+\int_0^T\!\!\int_A\abs[\big]{\nabla(V+\Kop[\rho])}\rho\dd{x}\dd{t}.
    \end{equation}
\end{lemma}
\begin{proof}
    From the momentum identity, \(\nabla P(\rho)\) is a function on \((0,T)\times A\) and \(\abs{\nabla P(\rho)}\le\rho\abs{w}+\rho\abs{\nabla(V+\Kop[\rho])}\).
    By Cauchy--Schwarz and \(\norm{\rho_t}_{L^1}\le1\), the first term contributes at most \(T^{1/2}\bigl(\int_0^T\!
    \int\rho\abs{w}^2\bigr)^{1/2}\), and the second is the last term of~\eqref{eq:nabla-P-L1-bound}.
    For a.e.~\(t\in(0,T)\), we use the lower bound \(\freeEnergy(\rho_t)\ge-\bar{\mathtt c}_1-\bar{\mathtt c}_2\momentBound\) from~\eqref{eq:potential-energy-bound} in~\eqref{eq:EDI-limit}.
    Letting \(t\uparrow T\) through these times gives \(\int_0^T\!
    \int\rho\abs{w}^2\le\freeEnergyBound+\bar{\mathtt c}_1+\bar{\mathtt c}_2\momentBound\), hence~\eqref{eq:nabla-P-L1-bound}.
    Finally, \(\int U(\rho_t)\le\freeEnergy(\rho_t)+(c_V + c_K)(1+\momentBound)\le\freeEnergyBound+(c_V + c_K)(1+\momentBound)\) by~\eqref{eq:potential-negative-parts}, so \Cref{lem:pressure-L1} gives \(P(\rho)\in L^\infty(0,T;L^1(\generalDomain))\).
\end{proof}
The field \(w\) in the hypotheses is the velocity of \(\rho\): the momentum identity gives \(w=\velocity\) almost everywhere on \(\{\rho>0\}\cap((0,T)\times A)\).
Together with the \(L^\infty(0,T;L^1)\) bound on the pressure, the gradient bound makes the pressure equi-integrable, which is what the limit in the diffusion term needs.
H\"older's inequality and the Sobolev embedding on each time slice give the following estimate after integration in time.

\begin{lemma}[Integrability from a gradient bound]\label{lem:sobolev-interpolation}
    Let \(G\subset\R^d\) be a bounded Lipschitz domain. There is a constant \(C_G\), depending only on \(d\) and \(G\), such that for every \(T>0\) and \(f\in L^\infty(0,T;L^1(G))\cap L^1(0,T;W^{1,1}(G))\),
    \[
        \int_0^T\!\int_G\abs{f}^{1+1/d}\dd{x}\dd{t}
        \le C_G\norm{f}_{L^\infty(0,T;L^1(G))}^{1/d}
        \norm{f}_{L^1(0,T;W^{1,1}(G))}.
    \]
    In particular, a family bounded in \(L^\infty(0,T;L^1(G))\) and \(L^1(0,T;W^{1,1}(G))\) is bounded in \(L^{1+1/d}((0,T)\times G)\), hence equi-integrable.
\end{lemma}

\section{The problem on bounded domains}\label{sec:bounded-domain}

We will prove existence of solutions under the following notion.
\begin{definition}[Weak solution in \(\domain\)]
    \label{def:weak_solution_bounded}
    A non-negative \(\rho\in L_{\mathrm{loc}}^\infty([0,\infty); L^1(\domain))\) is a weak solution to~\eqref{eq:ade} in \(\domain\) with the no-flux condition~\eqref{eq:no-flux} and initial datum \(\rho_0\) if \(P(\rho)\in L^1_{\mathrm{loc}}([0,\infty)\times\overline\domain)\) and, for any \(\varphi\in C_c^\infty([0,\infty)\times\overline\domain)\) with \(\normal\cdot\nabla\varphi=0\) on \([0,\infty)\times\partial\domain\),
    \begin{equation}\label{eq:weak-form-bounded}
        \int_0^\infty\!\!\int_\domain\Bigl[\rho\,\partial_t\varphi+P(\rho)\Delta\varphi-\rho\nabla\varphi\cdot\nabla\bigl(V+\Kop[\rho]\bigr)\Bigr]\dd{x}\dd{t}+\int_\domain\varphi(0,\cdot)\rho_0\dd{x}=0.
    \end{equation}
\end{definition}
Taking \(\varphi\) independent of \(x\) shows that weak solutions in \(\domain\) conserve mass: \(\int_\domain\rho_t\dd{x}=\int_\domain\rho_0\dd{x}\) for a.e.~\(t\).

\subsection{The problem with known drift}\label{sec:local}
The construction starts on a bounded domain, with the interaction term frozen into a prescribed drift.
Let \(\domain\subset\R^d\) be a bounded domain with smooth boundary and fix \(T>0\).
We study the initial--boundary value problem
\begin{equation*}
    \label{eq:parabolic_P}\tag{C\(_\domain\)}
    \begin{cases}
        \partial_t u = \Delta P(u) + \nabla \cdot (u E)   & \text{in } \cyl,      \\
        \normal  \cdot \bigl(\nabla P(u) + u E \bigr) = 0 & \text{on } \cyllat,   \\
        u(0,\cdot) = u_{0}                                & \text{in } {\domain}.
    \end{cases}
\end{equation*}
Here \(E\colon\cylcl\to\R^d\) is prescribed and gives the transport velocity \(-E\), with \(E=\nabla(V+\Kop[\rho])\) in the coupled problem.
We write \(C^{1,2}(\cylcl)\) for the functions \(u\) such that \(u\), \(\partial_tu\), \(\nabla u\) and \(D^2u\) are continuous on \(\cylcl\), and \(\cpar{\ell}(\cylcl)\) for the parabolic H\"older space of order \(\ell\) in space and \(\ell/2\) in time.
A \emph{classical solution} is a function \(u\in C^{1,2}(\cylcl)\) satisfying the three relations pointwise.

\begin{lemma}[Maximum bound]\label{lem:bounds}
    Let \(P\in C^1(\R)\) with \(P'\ge0\), let \(E\in L^\infty(0,T;W^{1,\infty}(\domain;\R^d))\) with \(\normal\cdot E\ge0\) on \(\cyllat\), and let \(u\) be a classical solution of \eqref{eq:parabolic_P} with \(u_0\ge0\).
    Then \(0\le u\le M\) on \(\cylcl\), where
    \begin{equation}\label{eq:M}
        M \coloneqq \norm{u_0}_{L^\infty(\domain)}\exp\bigl(T\norm{(\nabla\cdot E)^+}_{L^\infty(\cyl)}\bigr).
    \end{equation}
\end{lemma}
\noindent
This follows from \(L^p\) estimates by letting \(p\to\infty\).

On the range \([0,M]\) we set
\begin{equation}\label{eq:LambdaP-GP}
    \Lambda_{P,M} \coloneqq \max_{[0,M]}P',
    \qquad
    G_P(z) \coloneqq \int_0^z sP'(s)\dd{s},
\end{equation}
and we assume the following bounds on the drift:
\begin{equation}\label{eq:LE}
    \norm{E(t,\cdot)}_{C^2(\overline\domain)} \le \Lambda_E,
    \qquad
    \norm{E(t,\cdot) - E(s,\cdot)}_{C^1(\overline\domain)} \le L_E\,\abs{t-s}, \quad s,t \in [0,T].
\end{equation}
Here, for \(f\in C^k\), \(k\ge0\), \(\norm{f}_{C^k}\) is the sum of the suprema of all derivatives of order at most \(k\) of all components of \(f\).
In particular, \(\norm{\nabla\cdot E}_{L^\infty}\le\norm{E}_{C^1}\).

\begin{theorem}[Classical solvability with prescribed drift]\label{thm:local_existence}
    Let \(d\ge1\), let \(\domain\subset\R^d\) be a bounded domain with smooth boundary, and let \(T>0\).
    Let \(P\colon[0,\infty)\to\R\), \(E\colon\cylcl\to\R^d\) and \(u_0\colon\overline\domain\to\R\) satisfy the following assumptions:
    \begin{enumassumption}
        \item\label{itm:hyp-P} \(P \in C^3([0,\infty))\) with \(P' > 0\) on \([0,\infty)\),
        \item\label{itm:hyp-E} \(E(t,\cdot)\in C^2(\overline\domain;\R^d)\) for every \(t\in[0,T]\), \(E\) satisfies~\eqref{eq:LE} for some constants \(\Lambda_E,L_E\ge0\), and \(\normal \cdot E \ge 0\) on \(\cyllat\),
        \item\label{itm:hyp-u0} \(u_0 \in C^{2+\alpha} (\overline{\domain})\) for some \(\alpha\in(0,1)\),
        is non-negative, \(u_0 \not\equiv 0\), and
        \(\normal\cdot\bigl(\nabla P(u_0)+u_0E(0,\cdot)\bigr)=0\) on \(\partial\domain\).
    \end{enumassumption}
    Then there exist \(\beta \in (0,\alpha]\) and a unique classical solution \(u\in\cpar{2+\beta}(\cylcl)\) of \eqref{eq:parabolic_P}.
    It satisfies \(0 \le u \le M\), is strictly positive on \(\cylpos\), and
    \begin{equation}\label{eq:second-energy}
        \begin{aligned}
            \sup_{t\in[0,T]} \norm{\nabla P(u)(t)}_{L^2(\domain)}^2
            \le{} & \norm{\nabla P(u_0)}_{L^2(\domain)}^2
            +2\Lambda_{P,M}\Lambda_E^2\norm{\nabla u}_{L^2(\cyl)}^2      \\
                  & +2\Lambda_{P,M}\Lambda_E^2M\norm{u_0}_{L^1(\domain)}
            T +2\abs{\partial\domain}\,G_P(M)\bigl(2\Lambda_E+TL_E\bigr).
        \end{aligned}
    \end{equation}
\end{theorem}

\Cref{thm:local_existence} follows from the classical theory of Lady\v{z}enskaja, Solonnikov and Ural'ceva~\cite[Ch.~V, \S7]{ladyzenskaja1968linear}.
As the theory requires a time-differentiable drift, we first extend \(E\) by \(E(0,\cdot)\) to negative times and mollify it in time using only past values.
The mollified drift satisfies~\ref{itm:hyp-E} with the same constants and coincides with \(E\) at \(t=0\), so~\ref{itm:hyp-u0} is preserved.
Since solutions are bounded by \(M\) (\Cref{lem:bounds}), we may modify \(P\) outside \([0,M]\), and~\cite[Theorem~7.4]{ladyzenskaja1968linear} yields classical solutions of the approximate problems.
By~\eqref{eq:LE}, the time derivatives of the mollified drifts are bounded by \(L_E\) in \(C^1(\overline\domain)\), so~\cite[Ch.~V, Theorem~7.2, (7.33)]{ladyzenskaja1968linear} gives a uniform bound for the approximate solutions \(u\) in \(\cpar{1+\delta}(\cylcl)\) for some \(\delta>0\).
Set \(\beta\coloneqq\min\{\delta,\alpha\}\).
Since~\eqref{eq:LE} also bounds the mollified drifts in \(\cpar{1+\beta}(\cylcl)\) and \(\normal\) is smooth, the Neumann datum \(-u\,\normal\cdot E\) for \(P(u)\) is uniformly bounded in \(\cpar{1+\beta}(\cyllatcl)\).
Applying the Schauder estimate~\cite[Ch.~IV, Theorem~5.3]{ladyzenskaja1968linear} to \(\partial_t p-P'(u)\Delta p=P'(u)\nabla\cdot(uE)\) with \(p=P(u)\) now gives a uniform \(\cpar{2+\beta}(\cylcl)\) bound for \(p\), hence for \(u\) since \(P'>0\) on \([0,M]\).
By the Arzel\`a--Ascoli theorem, a subsequence of the approximate solutions converges in \(C^{1,2}(\cylcl)\) to a classical solution of~\eqref{eq:parabolic_P} with the same \(\cpar{2+\beta}(\cylcl)\) bound.

The bound~\eqref{eq:second-energy} is obtained by testing the approximate equations with \(\partial_tP(u)\), rigorously with difference quotients in time.
Since \(\normal\cdot\nabla P(u)=-u\,\normal\cdot E\) on \(\cyllat\) and \(G_P'(s)=sP'(s)\),
\[
    \int_\domain P'(u)\abs{\partial_tu}^2\dd{x}+\frac12\frac{\dd}{\dd{t}}\int_\domain\abs{\nabla P(u)}^2\dd{x} =\int_\domain\partial_tP(u)\,\nabla\cdot(uE)\dd{x}-\int_{\partial\domain}\partial_tG_P(u)\,\normal\cdot E\dd{S}.
\]
Young's inequality absorbs the first term on the right, with \(\abs{\nabla\cdot(uE)}^2\le2\Lambda_E^2(\abs{\nabla u}^2+u^2)\) and \(\int_0^T\!\int_\domain u^2\le MT\norm{u_0}_{L^1(\domain)}\).
Integrating the boundary term by parts in time bounds it by \(\abs{\partial\domain}\,G_P(M)(2\Lambda_E+TL_E)\).
The resulting bound is uniform in the approximation of \(E\) and passes to the limit.
Uniqueness follows from \(L^1\)-contraction.
For positive times the strong maximum principle shows that \(u>0\) in \(\domain\).
At a point of \(\partial\domain\) where \(u=0\), the no-flux condition would give \(\normal\cdot\nabla u=0\), contradicting Hopf's lemma.

\begin{remark}[Time regularity of the drift]\label{rem:boundary-rigidity}
    Since \(u>0\) on \(\cylpos\), the boundary condition can be rewritten as
    \begin{equation}\label{eq:boundary-rigidity}
        \normal\cdot E = -\frac{P'(u)\,\normal\cdot\nabla u}{u} \qquad \text{on } (0,T)\times \partial \domain,
    \end{equation}
    and for \(u\in\cpar{2+\beta}(\cylcl)\) the right-hand side is H\"older continuous in time with exponent \((1+\beta)/2>1/2\) on \([\tau,T]\times\partial\domain\) for every \(\tau>0\).
    So a drift that is only \(\tfrac12\)-H\"older in time need not admit a solution in this class, which is why the fixed-point argument of \Cref{sec:existence-approx} is set in a class of time-Lipschitz curves.
\end{remark}

Alternatively, a version of \Cref{thm:local_existence} with less regular solutions could be obtained from Amann's theory of quasilinear parabolic equations~\cite{Amann1990} as was done, e.g., in~\cite{Carrillo+Fernandez-Jimenez+GC2024JDE}.
\subsection{Nondegenerate approximation}\label{sec:approximation}

Throughout this section and \Cref{sec:bounded}, \(\domain\) is a bounded convex domain with smooth boundary, and~\ref{itm:datum-B}--\ref{itm:grad-growth-B} hold in \(\domain\).
\Cref{thm:local_existence} requires a non-degenerate diffusion, smooth data and a transport velocity pointing inward or tangentially at the boundary.
We therefore regularise the problem as in~\cite[Appendix~A]{Carrillo2003}.
For \(\ve\in(0,\ve_0]\), with \(\ve_0<\tfrac12\) chosen sufficiently small below, we consider

\begin{equation*}
    \label{eq:IBVP-aprox}\tag{C\(_\domain^{(\ve)}\)}
    \begin{cases}
        \partial_t \rho^\ve = \nabla \cdot \bigl( \nabla \smoothP(\rho^\ve) + \rho^\ve \nabla ( \smoothV + \Kope ) \bigr) & \text{in } \cyl,    \\
        \normal \cdot \bigl( \nabla \smoothP(\rho^\ve) + \rho^\ve \nabla ( \smoothV + \Kope ) \bigr) = 0                  & \text{on } \cyllat, \\
        \rho^\ve(0,\cdot) = \rho_0^\ve                                                                                    & \text{in } \domain,
    \end{cases}
\end{equation*}
where \(\Kope(t,x)=\int_\domain\smoothK(x,y)\rho^\ve(t,y)\dd{y}\).
Here \(\smoothP\), \(\smoothV\), \(\smoothK\) and \(\rho_0^\ve\) are the regularisations constructed below, similar to those of~\cite{Carrillo2003,Carrillo+Fernandez-Jimenez+GC2024JDE}.
Let \(\mollifier[1]\) and \(\mollifier[d]\) be standard mollifiers on \(\R\) and \(\R^d\) supported in \(B_\ve\).

\emph{Pressure.}
We lift the pressure derivative above the floor \(\ve/(1+s)\) and smooth it,
\[
    (\smoothP)'\coloneqq\max\Bigl\{P',\frac{\ve}{1+s^+}\Bigr\}\ast\mollifier[1], \qquad \smoothP(s)\coloneqq\int_0^s(\smoothP)'(\tau)\dd{\tau},
\]
with \(P'\) extended by \(P'(0^+)\) to \((-\infty,0]\), that is, with \(P\) extended linearly by \(P(s)=P'(0^+)s\) for \(s<0\), and define \(\smoothU\) by \((\smoothU)''(s)=(\smoothP)'(s)/s\), \(\smoothU(0)=0\), \(\smoothU(1)=U(1)\).
Then \((\smoothP)'(s)\ge\ve/(2+s)\) and \(\smoothP=s(\smoothU)'-\smoothU\).
A constant floor \(\ve\) would add to \(\smoothU\) a term of order \(\ve s\log s\), which a superlinear \(U\) need not dominate.
We say that a non-decreasing \(P\colon[0,\infty)\to[0,\infty)\) satisfies the inverse-modulus estimate with moduli \((\omega_{P,N})_{N\ge1}\) if
\begin{equation}\label{eq:p-inverse-modulus}%
    \abs{s_2-s_1}\le\omega_{P,N}\bigl(\abs{P(s_2)-P(s_1)}\bigr)\qquad\text{for all }N\ge1\text{ and }s_1,s_2\in[0,N].
\end{equation}

Since the pressure \(P\) is continuous and strictly increasing, \(P^{-1}\) is uniformly continuous on each \([0,P(N)]\), so \(P\) satisfies~\eqref{eq:p-inverse-modulus}.

\emph{Potentials.}
Near \(\partial\domain\), direct convolution would sample the potentials outside \(\domain\).
The regularised drift must also satisfy \(\normal\cdot\nabla(\smoothV+\Kope)\ge0\) on the boundary, as required by \Cref{thm:local_existence}.
We therefore mollify at points contracted towards the origin, and then correct the normal derivative in a boundary layer.
The problem is invariant under translations of \(\domain\), \(V\), \(\kernel\) and \(\rho_0\), so we may assume that \(0\in\domain\).
Let \(r_\domain\coloneqq\dist(0,\partial\domain)\), \(R_\domain\coloneqq\sup_\domain\abs{x}\), \(C_s\coloneqq1+2R_\domain/r_\domain\) and \(\theta_\ve\coloneqq1-2\ve/r_\domain\).
As \(\partial\domain\) is smooth, there is \(r_{\partial\domain}>0\) such that, on \(\{x\in\overline\domain\suchthat\dist(x,\partial\domain)<r_{\partial\domain}\}\), the function \(\dist(\cdot,\partial\domain)\) is smooth, every point has a unique nearest point on \(\partial\domain\), and \(-\nabla\dist(\cdot,\partial\domain)\) is the outward normal at that point~\cite[Lemma~14.16 and its proof]{GilbargTrudinger2001}.
In particular, \(\nabla\dist(\cdot,\partial\domain)=-\normal\) on \(\partial\domain\).
Take \(\ve_0\le\min\{r_\domain/4,r_{\partial\domain}/(2C_s)\}\).

Since \(\domain\) is convex and contains \(B_{r_\domain}(0)\), it contains \(B_{2\ve}(\theta_\ve x)\) for every \(x\in\overline\domain\).
We set
\[
    \begin{aligned}
        V^\ve_1(x)    & \coloneqq\int_{B_\ve(0)} V(\theta_\ve x-z)\,\mollifier[d](z)\dd{z}, \\
        \smoothK(x,y) & \coloneqq\int_{B_\ve(0)}\int_{B_\ve(0)}
        \kernel(\theta_\ve x-z,\theta_\ve y-w)\,\mollifier[d](z)\,\mollifier[d](w)\dd{w}\dd{z},
    \end{aligned}
\]
which are smooth on \(\overline\domain\) and \(\overline\domain\times\overline\domain\) and use only the values of \(V\) in \(\domain\) and of \(\kernel\) in \(\domain\times\domain\).
The largest error in the boundary sign of their drift is
\begin{equation}\label{eq:kappa}
    \kappa_\ve\coloneqq\max_{x\in\partial\domain,\ y\in\overline\domain}\Bigl[-\normal(x)\cdot\nabla_x\bigl(V^\ve_1(x)+\smoothK(x,y)\bigr)\Bigr]^+.
\end{equation}
It is bounded by the Lipschitz constants of \(V\) and \(\kernel\).

\begin{lemma}[Vanishing boundary error]\label{lem:kappa}
    If \(V\) and \(\kernel\) satisfy~\eqref{eq:conf-bdry}, then \(\kappa_\ve\to0\) as \(\ve\to0\).
\end{lemma}
\begin{proof}
    At \(x\in\partial\domain\), the gradients of \(V^\ve_1\) and \(\smoothK\) share the chain-rule factor \(\theta_\ve\) and average the gradients of \(V\) and \(\kernel\) over the same points \(x'\) in the first variable, which lie in \(\domain\) with \(\abs{x'-x}<C_s\ve\), so \(\dist(x',\partial\domain)<C_s\ve\).
    Since \(C_s\ve<r_{\partial\domain}\), \(-\nabla\dist(x',\partial\domain)\) is the outward normal at the point of \(\partial\domain\) nearest to \(x'\), which lies within \(2C_s\ve\) of \(x\).
    As the normal is Lipschitz near \(\partial\domain\) and the gradients are bounded uniformly in \(\ve\), replacing \(-\nabla\dist(x',\partial\domain)\) by \(\normal(x)\) costs \(C\ve\), so
    \[
        \kappa_\ve\le\Bigl(\esssup_{\substack{(x',y')\in\domain\times\domain\\ \dist(x',\partial\domain)<C_s\ve}}\nabla\dist(x',\partial\domain)\cdot\bigl(\nabla V(x')+\nabla_x\kernel(x',y')\bigr)+C\ve\Bigr)^+,
    \]
    which tends to zero by~\eqref{eq:conf-bdry}.
\end{proof}

\begin{figure}[htbp]
        \centering
        \includestandalone[mode=image]{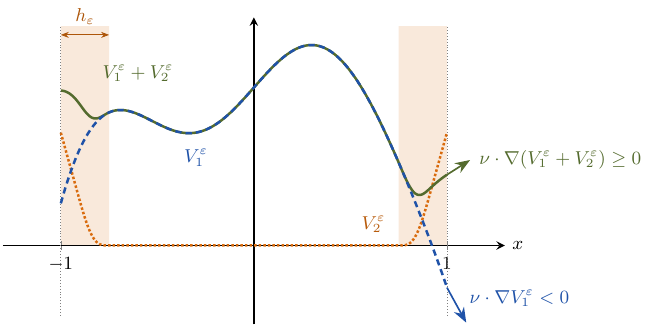}
        \caption{The boundary correction on \(\domain=(-1,1)\), with \(\kernel=0\).
            The uncorrected potential \(V^\ve_1\) (blue, dashed) is non-convex and has \(\normal\cdot\nabla V^\ve_1<0\) at both endpoints, so the drift \(-(V^\ve_1)'\) points outward there.
            The correction \(V^\ve_2\) (orange, dotted) vanishes outside the collar of width \(h_\ve\) (shaded) and has outward slope \(\kappa_\ve\), the largest defect, at \(\partial\domain\).
            Hence \(V^\ve_1+V^\ve_2\) (green, solid) has non-negative outward slope at both endpoints, zero where the defect is largest.
        }
        \label{fig:barrier}
    \end{figure}

Fix a smooth \(\psi\colon[0,\infty)\to\R\) supported in \([0,1]\) with \(\psi'(0)=-1\), and set
    \[
        \smoothV\coloneqq V^\ve_1+V^\ve_2,
        \qquad
        V^\ve_2(x)\coloneqq\kappa_\ve h_\ve\,\psi\bigl(\dist(x,\partial\domain)/h_\ve\bigr),
        \qquad
        h_\ve\coloneqq
        \begin{cases}
            r_{\partial\domain}/2 & \text{if \eqref{eq:conf-bdry} holds}, \\
            \ve                   & \text{otherwise}.
        \end{cases}
    \]
    Since \(\nabla\dist(\cdot,\partial\domain)=-\normal\) on \(\partial\domain\), the correction \(V^\ve_2\) has outward normal derivative exactly \(\kappa_\ve\) there.
    Its height, gradient and second derivatives are bounded by \(C\kappa_\ve h_\ve\), \(C\kappa_\ve\) and \(C\kappa_\ve/h_\ve\), respectively.
    Under~\eqref{eq:conf-bdry}, \Cref{lem:kappa} and the fixed width give \(\norm{\Delta V^\ve_2}_\infty\to0\), as required for the \(L^\infty\) estimate.
    Otherwise \(h_\ve=\ve\), so \(V^\ve_2\to0\) uniformly and \(\nabla V^\ve_2\) vanishes at each interior point for all sufficiently small \(\ve\).
    The correction is illustrated in \Cref{fig:barrier}.

    \emph{Initial data.}
    We remove the mass within distance \(2\ve\) of \(\partial\domain\), restore the unit mass and mollify,
    \[
        \rho_0^\ve\coloneqq f_\ve\ast\mollifier[d], \qquad
        f_\ve\coloneqq\zeta_\ve\rho_0\ind_{\{\dist(\cdot,\partial\domain)>2\ve\}}, \qquad
        \zeta_\ve\coloneqq\Bigl(\int_{\{\dist(\cdot,\partial\domain)>2\ve\}}\rho_0\dd{x}\Bigr)^{-1}.
    \]
    By monotone convergence, \(\zeta_\ve\searrow1\), and we take \(\ve_0\) so small that \(\zeta_\ve\le2\).

    \begin{lemma}[Regularised data]\label{lem:regularisation}
    Let \(d\ge1\), let \(\domain\subset\R^d\) be a bounded convex domain with smooth boundary and \(0\in\domain\), and assume~\ref{itm:datum-B}--\ref{itm:grad-growth-B} in \(\domain\).
    Let \(\smoothP\), \(\smoothU\), \(\smoothV\), \(\smoothK\) and \(\rho_0^\ve\) be the regularisations constructed above.
    If \(\ve_0\) is sufficiently small, then for every \(\ve\in(0,\ve_0]\) the following hold, with constants independent of \(\ve\).
\begin{enumconclusion}
    \item\label{itm:reg-datum} \(\rho_0^\ve\in C_c^\infty(\domain)\) is a probability density, so the compatibility condition of \Cref{thm:local_existence} holds trivially.
    Moreover, \(\rho_0^\ve\to\rho_0\) in \(L^1(\domain)\), and \(\norm{\rho_0^\ve}_{L^\infty(\domain)}\le\zeta_\ve\norm{\rho_0}_{L^\infty(\domain)}\) if \(\rho_0\in L^\infty(\domain)\).
    \item\label{itm:reg-potentials} \(\smoothV\) and \(\smoothK\) are smooth up to the boundary and
    \begin{equation}\label{eq:boundary-sign}
        \normal(x)\cdot\nabla_x\bigl(\smoothV(x)+\smoothK(x,y)\bigr)\ge0
        \qquad\text{for } x\in\partial\domain,\ y\in\overline\domain.
    \end{equation}
    They converge uniformly to \(V\) and \(\kernel\), their gradients are bounded uniformly in \(\ve\) and converge a.e., and they satisfy~\eqref{eq:conf-V}--\eqref{eq:grad-growth-kernel} with each constant increased by at most one.
    \item\label{itm:reg-convergence} \(\abs{\smoothP(\tau)-P(\tau)}\le C_N\min\{\tau,\ve\}\) for \(0\le\tau\le N\), so \(\smoothP\to P\) and \(\smoothU\to U\) locally uniformly on \([0,\infty)\).
    \item\label{itm:reg-energy} \(\smoothU\) is continuous on \([0,\infty)\), smooth and strictly convex on \((0,\infty)\), satisfies the doubling condition, the constants \(\mathtt m\) in \Cref{lem:U-neg-tail} are uniformly bounded, and
    \begin{equation}\label{eq:Uve-compare}
        \tfrac12U(s)-C_{\mathrm{reg}}(1+s)\le\smoothU(s)\le C_{\mathrm{reg}}\bigl(1+U^+(s)\bigr).
    \end{equation}
    In particular, \(\smoothU\) is superlinear.
    \item\label{itm:reg-modulus} \(\smoothP\) satisfies~\eqref{eq:p-inverse-modulus} with \(\omega_{\smoothP,N}(r)\coloneqq\omega_{P,N+1}(2r)\), independent of \(\ve\).
\end{enumconclusion}
In particular, the regularised data satisfy~\ref{itm:datum-B}--\ref{itm:grad-growth-B} in \(\domain\) uniformly in \(\ve\).
\end{lemma}
\begin{proof}
    Truncation and mass normalisation converge in \(L^1\), and convolution preserves mass and contracts both the \(L^1\) and \(L^\infty\) norms, giving~\ref{itm:reg-datum}.
    The correction is bounded by \(\kappa_\ve h_\ve\norm{\psi}_\infty\), its gradient by \(\kappa_\ve\norm{\psi'}_\infty\), and \(\kappa_\ve\) is bounded by the Lipschitz constants of \(V\) and \(\kernel\).
    Under~\eqref{eq:conf-bdry}, \Cref{lem:kappa} gives \(\kappa_\ve\to0\), so the correction tends to zero in \(C^1\).
    Otherwise \(h_\ve=\ve\), so it tends to zero uniformly and its gradient vanishes wherever \(\dist(x,\partial\domain)>\ve\).
    Hence the correction does not affect these limits.
    The Lipschitz bounds give uniform convergence of the potentials.
    Their mollified gradients converge at Lebesgue points since all sampling points are within \(C_s\ve\) of the evaluation point in each variable.
    On the bounded domain, the right-hand sides of~\eqref{eq:conf-V}--\eqref{eq:grad-growth-kernel} vary by \(O(\ve)\) across these samples, so after decreasing \(\ve_0\) the increase in each bound is absorbed by adding one to its constant.

    The correction adds exactly \(\kappa_\ve\) to the outward normal derivative on \(\partial\domain\), so~\eqref{eq:boundary-sign} holds by~\eqref{eq:kappa}.

    Keeping only the half \(z\le0\) of the symmetric mollifier, where \(\max\{P',\ve/(1+s^+)\}(s-z)\ge P'(s-z)\), gives \(\smoothP(s_2)-\smoothP(s_1)\ge\tfrac12\bigl(P(s_2+h)-P(s_1+h)\bigr)\) for \(0\le s_1\le s_2\) and some \(h\in[0,\ve]\).
    As \(s_i+h\in[0,N+1]\) and \(\omega_{P,N+1}\) is non-decreasing, \eqref{eq:p-inverse-modulus} for \(P\) gives~\ref{itm:reg-modulus}.

    With the linear extension \(P(s)=P'(0^+)s\) for \(s<0\), \(P\) is Lipschitz on \([-1,N+1]\) with constant \(\Lambda_{P,N+1}\) from~\eqref{eq:LambdaP-GP}, and \(P(0)=0\).
    For \(s\in[0,N]\), integrating the translated \(P'\) over \([0,s]\) gives \(\int\mollifier[1](z)\bigl(P(s-z)-P(-z)\bigr)\dd{z}\), which differs from \(P(s)\) by at most \(2\Lambda_{P,N+1}\ve\), since \(\abs{P(s-z)-P(s)}\le \Lambda_{P,N+1}\ve\) and \(\abs{P(-z)}\le \Lambda_{P,N+1}\ve\) for \(\abs{z}<\ve\).
    The floor adds at most \(N\ve\) on this interval.
    Moreover, \(0\le P'\le \Lambda_{P,N+1}\) and \(0\le(\smoothP)'\le \Lambda_{P,N+1}+1\) on \([0,N]\), so \(\abs{\smoothP(s)-P(s)}\le(2\Lambda_{P,N+1}+1)s\), and~\ref{itm:reg-convergence} follows.
    The normalisation at one gives
    \[
        U(s)=sU(1)+s\int_1^s P(\tau)\tau^{-2}\dd{\tau} \qquad\text{for all }s>0,
    \]
    and the same identity holds for \(\smoothU,\smoothP\).
    Since \(s\bigl|\int_1^s\tau^{-2}\dd{\tau}\bigr|=|s-1|\), local uniform pressure convergence gives local uniform energy convergence up to zero.
    In particular it suffices to prove~\eqref{eq:Uve-compare} for \(s\ge1\).

    The increment bound with \(s_1=0\) gives \(\smoothP(s)\ge\tfrac12(P(s)-P(1))\), which yields the lower energy bound on integration.
    For the upper bound, \(\smoothP(\tau)\le P(\tau+\ve)+P'(0^+)\ve+2\ve\log(1+\tau)\).
    Indeed, the translated \(P'\) integrates to \(P(\tau-z)-P(-z)\le P(\tau+\ve)+P'(0^+)\ve\) by monotonicity and the linear extension, and the translated floor is bounded by \(2\ve/(1+\tau)\).
    The last two terms therefore contribute at most \(\ve s\int_1^\infty\bigl(P'(0^+)+2\log(1+\tau)\bigr)\tau^{-2}\dd{\tau}\le C\ve s\).
    For \(\tau\ge1\), monotonicity gives \(P(\tau+\ve)\le P(2\tau)\), and
    \[
        s\int_1^s P(2\tau)\tau^{-2}\dd{\tau}=U(2s)-sU(2).
    \]
    Doubling bounds \(U(2s)\) by \(C(1+U^+(s))\), and superlinearity absorbs the linear terms, proving~\eqref{eq:Uve-compare}.
    For all sufficiently large \(s\), the lower bound gives \(\smoothU(s)\ge U(s)/4\) uniformly in \(\ve\).
    The upper bound and~\ref{itm:doubling-B} then give doubling for \(\smoothU\) with uniform constants.
    Finally, \(\sup_{[0,1]}(\smoothP)'\) is uniformly bounded and \((\smoothU)'(1)=U(1)+\smoothP(1)\), giving the asserted bound on \(\mathtt m\).
\end{proof}

Condition~\eqref{eq:conf-bdry} is not assumed in \Cref{lem:regularisation}; it is needed only for the \(L^\infty\) bound in \Cref{thm:main_existence_bounded}.
If the potentials satisfy~\eqref{eq:conf-bdry} and~\eqref{eq:laplacian-upper}, then \(\kappa_\ve\to0\) by \Cref{lem:kappa}, and the Laplacian of \(V^\ve_1+\smoothK\) in \(x\) is bounded above by \(\theta_\ve^2\Lambda\le\Lambda\).
Indeed, convolving~\eqref{eq:laplacian-upper} with the product mollifier preserves the inequality at \((\theta_\ve x,\theta_\ve y)\), and the factor \(\theta_\ve^2\) comes from the chain rule.
Adding the boundary correction gives
\begin{equation}\label{eq:reg-laplacian}
    \Delta\smoothV(x)+\Delta_x\smoothK(x,y)\le\Lambda+C_\psi\kappa_\ve , \text{ with } C_\psi\coloneqq \tfrac{r_{\partial\domain}}2\sup_\domain\abs{\Delta\bigl(\psi\bigl(\tfrac{2\dist(\cdot,\partial\domain)}{r_{\partial\domain}}\bigr)\bigr)}.
\end{equation}

Let \(\freeEnergy^\ve\) be the free energy built from \(\smoothU,\smoothV,\smoothK\).
Then
\begin{equation}\label{eq:initial-energy}
    \limsup_{\ve\to0}\freeEnergy^\ve(\rho_0^\ve)\le\freeEnergy(\rho_0).
\end{equation}
Indeed, the potential terms converge, since \(\smoothV\to V\) and \(\smoothK\to\kernel\) uniformly.
For the internal energy, recall that \(\rho_0^\ve=f_\ve\ast\mollifier[d]\).
By Jensen's inequality and \(\smoothU(0)=0\), \(\int_\domain\smoothU(\rho_0^\ve)\le\int_\domain\smoothU(f_\ve)\).
Moreover, \(\smoothU(f_\ve)\to U(\rho_0)\) a.e., since \(\smoothU\to U\) locally uniformly, and, by~\eqref{eq:Uve-compare}, \(\smoothU(f_\ve)\le C_{\mathrm{reg}}\bigl(1+U^+(2\rho_0)\bigr)\), which is integrable by~\ref{itm:doubling-B}, as \(U^+\) is non-decreasing and \(f_\ve\le2\rho_0\).
Fatou's lemma applied to \(C_{\mathrm{reg}}(1+U^+(2\rho_0))-\smoothU(f_\ve)\ge0\) gives~\eqref{eq:initial-energy}.

\subsection{Existence for the approximate problem}\label{sec:existence-approx}

As in \Cref{lem:regularisation}, \(\domain\subset\R^d\), \(d\ge1\), is a bounded convex domain with smooth boundary and \(0\in\domain\), and~\ref{itm:datum-B}--\ref{itm:grad-growth-B} hold in \(\domain\).
Fix \(\ve\in(0,\ve_0]\) and \(T>0\).
Since the drift in~\eqref{eq:IBVP-aprox} depends on the solution, we freeze it: for a non-negative \(\varphi\in C([0,T];L^1(\domain))\)
of unit mass let
\[
    E_\varphi\coloneqq\nabla\bigl(\smoothV+\Kope[\varphi]\bigr).
\]
We consider the frozen problem, that is,~\eqref{eq:parabolic_P} with \(P=\smoothP\), \(E=E_\varphi\) and \(u_0=\rho_0^\ve\):
\begin{equation}
    \label{eq:frozen}\tag{C\(_\domain^{\varphi}\)}
    \begin{cases}
        \partial_t u = \Delta\smoothP(u) + \nabla\cdot(uE_\varphi) & \text{in } \cyl,    \\
        \normal\cdot\bigl(\nabla\smoothP(u) + uE_\varphi\bigr) = 0 & \text{on } \cyllat, \\
        u(0,\cdot) = \rho_0^\ve                                    & \text{in } \domain.
    \end{cases}
\end{equation}
For \(\varphi\) smooth enough, let \(Z\varphi\) denote the classical solution of \eqref{eq:frozen}.
A fixed point of \(Z\) solves~\eqref{eq:IBVP-aprox}.

Since \(\varphi\) is non-negative and has unit mass,
\[
    \sup_t\norm{E_\varphi(t)}_{C^2(\overline\domain)}
    \le\Lambda_E\coloneqq\norm{\nabla\smoothV}_{C^2(\overline\domain)}+\norm{\nabla_x\smoothK}_{C^2(\overline\domain\times\overline\domain)}.
\]
Integrating~\eqref{eq:boundary-sign} against \(\varphi\) gives \(\normal\cdot E_\varphi\ge0\) on \(\cyllat\).
Hence, by \Cref{lem:bounds}, as \(\norm{(\nabla\cdot E_\varphi)^+}_{L^\infty(\cyl)}\le\Lambda_E\), and by testing with \(u\), every non-negative classical solution \(u\) of a frozen problem satisfies
\begin{equation}\label{eq:frozen-bounds}
    \norm{u}_{L^\infty(\cyl)}\le M\coloneqq\norm{\rho_0^\ve}_{L^\infty(\domain)}e^{\Lambda_ET},
    \qquad
    \norm{\nabla u}_{L^2(\cyl)}\le C_\nabla,
\end{equation}
with \(C_\nabla\) depending only on \(\ve\), \(\Lambda_E\), \(T\), \(M\) and \(\norm{\rho_0^\ve}_{L^2(\domain)}\).
From now on, \(M\) in~\eqref{eq:LambdaP-GP} and~\eqref{eq:second-energy} denotes this bound.

\Cref{thm:local_existence} needs a drift that is Lipschitz in time, and by~\eqref{eq:boundary-rigidity} continuity, or even \(C^{1/2}\) regularity, does not suffice.
We therefore iterate in a class of time-Lipschitz curves: for \(L>0\) let
\begin{equation}
    \label{eq:ST}
    \begin{aligned}
        \mathcal S_{T,L} \coloneqq \Big\{  \varphi\in C([0,T];L^1(\domain))
         & \text{ such that }
        \varphi \ge 0, \,
        \varphi(0)=\rho_0^\ve, \,
        \norm{\varphi(t)}_{L^1(\domain)}=1,\,
        \\
         & \qquad
        \norm{\varphi(t)-\varphi(s)}_{(C^1(\overline\domain))'}\le L\abs{t-s} \text{ for all } t,s \in [0,T]
        \Big\}
    \end{aligned}
\end{equation}
where \((C^1(\overline\domain))'\) is the dual norm.
The set \(\mathcal S_{T,L}\) contains the constant curve \(\rho_0^\ve\), is convex, and is closed in \(C([0,T];L^1(\domain))\), since \(\norm{\cdot}_{(C^1(\overline\domain))'}\le\norm{\cdot}_{L^1(\domain)}\).
Pairing~\eqref{eq:ST} with the derivatives of \(\smoothK(x,\cdot)\) shows that, for \(\varphi\in\mathcal S_{T,L}\), the drift \(E_\varphi\) satisfies~\eqref{eq:LE} with \(L_E\le2\norm{\smoothK}_{C^3(\overline\domain\times\overline\domain)}L\).

\begin{lemma}[Invariance]\label{lem:frozen}
    For any \(T>0\) there is \(L>0\) such that \(Z \suchthat \mathcal S_{T,L} \to \mathcal S_{T,L}\).
\end{lemma}
\begin{proof}
    Let \(\varphi\in\mathcal S_{T,L}\).
    The hypotheses of \Cref{thm:local_existence} hold: \((\smoothP)'>0\), the drift is as above, and the compatibility condition is trivial since \(\rho_0^\ve\in C_c^\infty(\domain)\).
    So \(u=Z\varphi\) exists, satisfies~\eqref{eq:frozen-bounds}, and conserves mass by the no-flux condition.
    Pairing the equation with \(\psi\in C^1(\overline\domain)\), \(\norm{\psi}_{C^1(\overline\domain)}\le1\), gives
    \[
        \norm{u(t)-u(s)}_{(C^1(\overline\domain))'} \le\Bigl(\Lambda_E+\abs{\domain}^{1/2}\sup_{\tau\in[0,T]}\norm{\nabla\smoothP(u(\tau))}_{L^2(\domain)}\Bigr)\abs{t-s}.
    \]
    By~\eqref{eq:second-energy} and~\eqref{eq:frozen-bounds}, the supremum squared is at most \(a_0+a_1L\), with \(a_0,a_1\) independent of \(L\).
    As \(\Lambda_E+\abs{\domain}^{1/2}(a_0+a_1L)^{1/2}=\mathcal O(L^{1/2})\), we may choose \(L\) large enough that
    \(\Lambda_E+\abs{\domain}^{1/2}(a_0+a_1L)^{1/2}\le L\).
\end{proof}

The key step is the bound on \(\nabla\smoothP(u)\) that is uniform in time, provided by the second-order estimate~\eqref{eq:second-energy}.
We now explain why a first-order estimate does not suffice.

\begin{remark}[Role of the second-order estimate]\label{rem:second-order-estimate}
    The first-order estimate in~\eqref{eq:frozen-bounds}, obtained by testing with \(u\), is not enough to prove \Cref{lem:frozen}.
    It bounds the flux \(J\coloneqq-(\nabla\smoothP(u)+uE_\varphi)\) only in \(L^2(\cyl)\), so the Cauchy--Schwarz inequality in time gives
    \[
        \norm{u(t)-u(s)}_{(C^1(\overline\domain))'}
        \le\int_s^t\norm{J(\tau)}_{L^1(\domain)}\dd{\tau}
        \le\abs{\domain}^{1/2}\norm{J}_{L^2(\cyl)}\abs{t-s}^{1/2}
        \qquad\text{for }0\le s\le t\le T.
    \]
    Thus \(u=Z\varphi\) would only be known to be \(\tfrac12\)-H\"older continuous in time, and so would the drift \(E_u\) of the next iteration, which is not enough for \Cref{thm:local_existence} (see \Cref{rem:boundary-rigidity}).
\end{remark}

To apply Banach's fixed-point theorem, we also need to control the difference of two solutions \(Z\varphi_1\) and \(Z\varphi_2\) by the difference of \(\varphi_1\) and \(\varphi_2\).

\begin{lemma}[Stability]\label{lem:frozen-stability}
    Let \(T>0\) and let \(L\) be as in \Cref{lem:frozen}.
    There is \(C_{\mathrm{stab}} > 0\) such that
    for each \(\varphi_1,\varphi_2\in\mathcal S_{T,L}\), there exists \(g\in L^2(0,T)\)
    such that
    for all \(t\in[0,T]\)
    \begin{equation}\label{eq:contraction-estimate}
        \norm{(Z\varphi_1-Z\varphi_2)(t)}_{L^1(\domain)}
        \le\int_0^tg(s)\,\norm{(\varphi_1-\varphi_2)(s)}_{L^1(\domain)}\dd{s},
        \qquad
        \norm{g}_{L^2(0,T)}\le C_{\mathrm{stab}}.
    \end{equation}
\end{lemma}
\begin{proof}
    Let \(u_i=Z\varphi_i\) and \(E_i=E_{\varphi_i}\).
    Testing the difference of the equations with a regularised sign of \(u_1-u_2\)
    and passing to the limit
    gives the \(L^1\)-estimate
    \[
        \norm{(u_1-u_2)(t)}_{L^1(\domain)} \le\int_0^t\Bigl(\int_\domain\abs[\big]{\nabla\cdot\bigl(u_2(E_1-E_2)\bigr)}\dd{x}+\int_{\partial\domain}u_2\abs{\normal\cdot(E_1-E_2)}\dd{S}\Bigr)\dd{s}.
    \]
    Since \(E_1-E_2=\nabla\Kope[\varphi_1-\varphi_2]\), we have \(\abs{E_1-E_2}+\abs{\nabla\cdot(E_1-E_2)}\le L_\kernel\norm{\varphi_1-\varphi_2}_{L^1(\domain)}\) with \(L_\kernel\) depending on \(\smoothK\).
    With \(0\le u_2\le M\) and unit mass this gives~\eqref{eq:contraction-estimate} with \(g=L_\kernel\bigl(\norm{\nabla u_2}_{L^1(\domain)}+1+M\abs{\partial\domain}\bigr)\), which is bounded in \(L^2(0,T)\) by~\eqref{eq:frozen-bounds}.
\end{proof}

Since \(g\) is controlled in \(L^2(0,T)\), a time-weighted norm makes \(Z\) a contraction on the whole interval \([0,T]\), and we obtain a solution of the regularised problem.

\begin{theorem}[Existence for the regularised problem]\label{thm:existence-approx}
    Problem~\eqref{eq:IBVP-aprox} has a unique non-negative classical solution \(\rho^\ve\in C^{1,2}(\cylcl)\), and \(\rho^\ve>0\) on \(\cylpos\).
\end{theorem}
\begin{proof}
    Let \(L\) be as in \Cref{lem:frozen} and equip \(\mathcal S_{T,L}\) with the Bielecki norm~\cite{Bielecki1956} \(\norm{\varphi}_\lambda\coloneqq\sup_te^{-\lambda t}\norm{\varphi(t)}_{L^1(\domain)}\), \(\lambda\coloneqq\max\{1,C_{\mathrm{stab}}^2\}\), equivalent to that of \(C([0,T];L^1(\domain))\).
    By \Cref{lem:frozen-stability} and the Cauchy--Schwarz inequality,
    \[
        \begin{aligned}
            e^{-\lambda t}\norm{(Z\varphi_1-Z\varphi_2)(t)}_{L^1(\domain)}
             & \le \int_0^t g(s)e^{-\lambda(t-s)}\dd{s}\,\norm{\varphi_1-\varphi_2}_\lambda \\
             & \le C_{\mathrm{stab}}(2\lambda)^{-1/2}\norm{\varphi_1-\varphi_2}_\lambda
            \le \tfrac1{\sqrt2}\norm{\varphi_1-\varphi_2}_\lambda,
        \end{aligned}
    \]
    so, by \Cref{lem:frozen}, \(Z\) is a contraction of \(\mathcal S_{T,L}\) on the whole interval \([0,T]\), and its fixed point \(\rho^\ve\) solves~\eqref{eq:IBVP-aprox}.
    Since \(\rho^\ve=Z\rho^\ve\) solves the frozen problem~\eqref{eq:frozen} with \(\varphi=\rho^\ve\), \Cref{thm:local_existence} shows that \(\rho^\ve>0\) on \(\cylpos\).
    For uniqueness, any non-negative classical solution \(u\) is Lipschitz in time with values in \(L^1(\domain)\) and solves the frozen problem with \(\varphi=u\).
    The proof of \Cref{lem:frozen-stability} applies to two such solutions using their bounds~\eqref{eq:frozen-bounds}, and Gr\"onwall's inequality gives uniqueness.
\end{proof}

\subsection{Existence on a bounded domain}\label{sec:bounded}

Let \(\domain\) be as in \Cref{sec:approximation}, and let \(\rho^\ve\) be the solutions of~\eqref{eq:IBVP-aprox} given by \Cref{thm:existence-approx}.
By uniqueness, they do not depend on \(T\).
We first let \(\ve\to0\) on a fixed domain.
In the approximation
by balls in \Cref{sec:whole-space}, the moment and dissipation estimates will also be uniform in the radius, while the pressure-gradient estimate will be used on each fixed ball.
As \(\rho_0\) may be unbounded, \(\norm{\rho_0^\ve}_{L^\infty(\domain)}\) need not be bounded uniformly in \(\ve\), and compactness rests on the energy estimates only.

\subsubsection{A compactness criterion}

We derive our \(L^1\) precompactness from the Riesz--Fréchet--Kolmogorov criterion.
Spatial translation estimates follow from a modulus of equi-integrability and the bound on \(\nabla P(\varrho)\) in \(L^1\).

\begin{lemma}[Equi-integrability]\label{lem:equi-integrability}
    Let \(U\in C([0,\infty))\) be convex with \(U(0)=0\) and \(U(s)/s\to+\infty\) as \(s\to\infty\).
    Let \((\varrho_\alpha)_{\alpha\in I}\) be a family of non-negative measurable functions on \(\R^d\) such that \(\sup_{\alpha\in I}\int_{\R^d}U^+(\varrho_\alpha)\dd{x}<\infty\).
    Then there is a modulus of continuity \(\omega_U\), depending only on \(U\) and this supremum, such that for every measurable \(A\subseteq\R^d\) of finite measure,
    \[
        \sup_{\alpha\in I}\int_A\varrho_\alpha\dd{x}\le\omega_U(\abs{A}).
    \]
\end{lemma}
\begin{proof}
    Write \(C\coloneqq\sup_{\alpha\in I}\int_{\R^d}U^+(\varrho_\alpha)\dd{x}\).
    By convexity and \(U(0)=0\), \(U(s)/s\) is non-decreasing.
    For \(k>0\) with \(U(k)>0\), we have \(s\le kU^+(s)/U(k)\) for \(s\ge k\), so splitting \(A\) at \(\varrho_\alpha=k\) gives \(\int_A\varrho_\alpha\dd{x}\le k\abs{A}+Ck/U(k)\) for every \(\alpha\in I\).
    We may therefore take \(\omega_U(r)\coloneqq\inf_{k>0:\,U(k)>0}\bigl(kr+Ck/U(k)\bigr)\), which tends to \(0\) as \(r\to0\) by superlinearity.
\end{proof}

The next lemma turns the \(L^1\) bound on \(\nabla P(\varrho)\) into a bound on the spatial translations of \(\varrho\), using~\eqref{eq:p-inverse-modulus} on bounded density ranges and \Cref{lem:equi-integrability} for large densities.
\begin{lemma}[Spatial translations]\label{lem:translation-bound}
    Let \(B\subset\R^d\) be a ball and let \(P\colon[0,\infty)\to[0,\infty)\) be non-decreasing and satisfy~\eqref{eq:p-inverse-modulus} with moduli \((\omega_{P,N})_{N\ge1}\).
    Let \(\varrho\ge0\) be measurable on \((0,T)\times B\), with \(\norm{\varrho_t}_{L^1(B)}\le1\) and \(P(\varrho_t)\in W^{1,1}(B)\) for a.e.~\(t\), and suppose that for some constant \(C_{0}>0\) and some modulus \(\omega_{0}\),
    \[
        \int_0^T\!
        \!\int_B\abs{\nabla P(\varrho)}\dd{x}\dd{t}\le C_{0},
        \qquad
        \int_A\varrho_t\dd{x}\le\omega_0(\abs{A})
        \quad\text{for a.e.~}t \in [0,T] \text{ and measurable }
        A\subseteq B.
    \]
    Then there is a modulus of continuity \(\overline\omega_B\) such that for every \(y\in\R^d\), with \(B_y\coloneqq B\cap(B-y)\),
    \[
        \norm{\varrho(\cdot,\cdot+y)-\varrho}_{L^1((0,T)\times B_y)}
        \le \overline\omega_B(\abs{y}),
    \]
    with modulus of continuity given by
    \[
        \overline\omega_B(h)\coloneqq \inf_{N\in\N}\Bigl(T\abs{B}\,\omega_{P,N}(h^{1/2})+Nh^{1/2}C_{0} +2T\,\omega_{0}(1/N)\Bigr).
    \]
\end{lemma}
\begin{proof}
    Set \(h=\abs{y}>0\), fix \(N\in\N\), and use \(\abs{a-b}\le\abs{\min\{a,N\}-\min\{b,N\}}+(a-N)^++(b-N)^+\).
    Since \(\abs{\{x\in B\suchthat\varrho_t(x)>N\}}\le1/N\) and both \(B_y\) and \(B_y+y\) lie in \(B\), equi-integrability bounds the two remainders, integrated in time, by \(2T\omega_0(1/N)\).
    For the truncated part, let \(f\coloneqq P(\min\{\varrho_t,N\})=\min\{P(\varrho_t),P(N)\}\).
    The Sobolev truncation rule gives \(f\in W^{1,1}(B)\) and \(\abs{\nabla f}\le\abs{\nabla P(\varrho_t)}\).
    Where \(\abs{f(x+y)-f(x)}\le h^{1/2}\), \eqref{eq:p-inverse-modulus} bounds the truncated density increment by \(\omega_{P,N}(h^{1/2})\).
    On the remaining set the increment is at most \(N\), and by Chebyshev's inequality this set has measure at most \(h^{-1/2}\norm{f(\cdot+y)-f}_{L^1(B_y)}\).
    Hence
    \[
        \int_{B_y}\abs[\big]{\min\{\varrho_t(x+y),N\}-\min\{\varrho_t(x),N\}}\dd{x}\le\abs{B}\,\omega_{P,N}(h^{1/2})+Nh^{-1/2}\norm{f(\cdot+y)-f}_{L^1(B_y)}.
    \]
    By convexity of \(B\), \(B_y+sy\subseteq B\) for \(0\le s\le1\).
    Integrating \(f(x+y)-f(x)=\int_0^1\nabla f(x+sy)\cdot y\dd{s}\) over \(B_y\) after taking absolute values gives \(\norm{f(\cdot+y)-f}_{L^1(B_y)}\le h\norm{\nabla f}_{L^1(B)}\) for smooth \(f\), and then for \(f\in W^{1,1}(B)\) by density.
    Integrating in time, using the gradient bound and adding the remainders gives
    \[
        \norm{\varrho(\cdot,\cdot+y)-\varrho}_{L^1((0,T)\times B_y)}
        \le T\abs{B}\,\omega_{P,N}(h^{1/2})+Nh^{1/2}C_0+2T\omega_0(1/N).
    \]
    Taking the infimum over \(N\in\N\) gives the asserted bound with \(\overline\omega_B(h)\).
    This function is non-decreasing, since each expression in the infimum is non-decreasing in \(h\).
    Lastly, let us show \(\overline\omega_B(0^+)=0\).
    Given \(\delta>0\), first choose \(N\) so that \(2T\omega_0(1/N)<\delta/2\), then take \(h\) small enough that the first two terms sum to less than \(\delta/2\).
\end{proof}

The next lemma combines \Cref{lem:equi-integrability,lem:translation-bound} with the continuity equation.
It is used both for \(\ve\to0\) in \(\domain\) and for \(R\to\infty\) in \Cref{sec:whole-space}, where the densities live on growing balls.
We therefore state it for extensions by zero to \(\generalDomain\), writing \(\zext\varrho\) for the extension of \(\varrho\).
\begin{lemma}[Compactness]\label{lem:compactness}
    Let \(\generalDomain\) be \(\domain\) or \(\R^d\), and let \(\domain_n\subseteq\generalDomain\) be open sets such that every compact subset of \(\generalDomain\) lies in \(\domain_n\) for all large \(n\).
    Let \(U\) satisfy the hypotheses of \Cref{lem:equi-integrability}, and let \(P_n\colon[0,\infty)\to[0,\infty)\) be non-decreasing and satisfy~\eqref{eq:p-inverse-modulus} with moduli \((\omega_N)_{N\ge1}\) independent of \(n\).
    Let \(\rho^n\ge0\) be measurable on \((0,T)\times\domain_n\) with \(\norm{\rho^n_t}_{L^1(\domain_n)}=1\) for a.e.~\(t\), and suppose that, with constants independent of \(n\),
    \begin{enumassumption}
        \item\label{itm:cpt-energy} \(\int_{\domain_n}
        U^+(\rho^n_t)\dd{x}\le C\) for a.e.~\(t\in(0,T)\), \item\label{itm:cpt-pressure} for every ball \(B\Subset\generalDomain\) there is \(C_B\) such that, for all large \(n\), \(P_n(\rho^n_t)\in W^{1,1}(B)\) for a.e.~\(t\) and \(\int_0^T\!
        \int_B\abs{\nabla P_n(\rho^n)}\dd{x}\dd{t}\le C_B\),
        \item\label{itm:cpt-time} there are velocity fields \(\velocity^n\) with \(\int_0^T\!\int_{\domain_n}\abs{\velocity^n}^2\rho^n\dd{x}\dd{t}\le C\) such that, for every \(\varphi\in C^1_c(\domain_n)\), the function \(t\mapsto\int\varphi\rho^n_t\dd{x}\) has weak derivative \(\int\nabla\varphi\cdot\velocity^n_t\,\rho^n_t\dd{x}\) on \((0,T)\).
    \end{enumassumption}
    Then a subsequence of \((\zext\rho^n)\)
    converges a.e.~on \((0,T)\times\generalDomain\) and in \(L^1((0,T)\times K)\) for every compact \(K\subset\generalDomain\), and in \(L^1((0,T)\times\generalDomain)\) if \(\generalDomain\) is bounded.

\end{lemma}
\begin{proof}
    \emph{Local compactness.}
    By~\ref{itm:cpt-energy} and \Cref{lem:equi-integrability}, \(\int_A\zext\rho^n_t\dd{x}\le\omega_U(\abs{A})\) for all \(n\), a.e.~\(t\) and measurable \(A\subseteq\generalDomain\) of finite measure.
    Fix balls \(B'\Subset B\Subset\generalDomain\) and let \(n\) be so large that \(B\subseteq\domain_n\) and~\ref{itm:cpt-pressure} holds on \(B\).
    Therefore, we can apply \Cref{lem:translation-bound} with \(\omega_0=\omega_U\) to get a modulus of continuity \(\overline\omega_B\) uniform in \(n\).
    For \(\abs{y}<\dist(B',\partial B)\) we have \(B'\subseteq B_y\), so \(\norm{\rho^n(\cdot,\cdot+y)-\rho^n}_{L^1((0,T)\times B')}\le\overline\omega_B(\abs{y})\).

    Fix a non-negative \(\eta\in C_c^\infty(B_1)\) with \(\int_{\R^d}\eta\dd{x}=1\) and, for \(0<\delta<\dist(B',\partial B)\), let \(\eta_\delta(x)\coloneqq\delta^{-d}\eta(x/\delta)\) be the corresponding spatial mollifier.
    Then the mollification error on \((0,T)\times B'\) is at most \(\overline\omega_B(\delta)\).
    For \(x\in B'\), the test function \(\varphi=\eta_\delta(x-\cdot)\in C_c^\infty(B)\) in~\ref{itm:cpt-time} gives
    \[
        (\rho^n_{t+\sigma}-\rho^n_t)\ast\eta_\delta=-\int_t^{t+\sigma}\nabla\cdot\bigl(\eta_\delta\ast(\rho^n_s\velocity^n_s)\bigr)\dd{s} \qquad\text{for a.e.~}(t,x)\in(0,T-\sigma)\times B'.
    \]
    By Cauchy--Schwarz, unit mass and the dissipation bound in~\ref{itm:cpt-time} give \(\norm{\rho^n\velocity^n}_{L^1((0,T)\times\domain_n)}\le(TC)^{1/2}\).
    Young's inequality and Fubini's theorem now give
    \[
        \int_0^{T-\sigma}\norm{\rho^n_{t+\sigma}-\rho^n_t}_{L^1(B')}\dd{t} \le2\overline\omega_B(\delta)+\sigma\norm{\nabla\eta_\delta}_{L^1}(TC)^{1/2} =2\overline\omega_B(\delta)+\frac{(TC)^{1/2}\norm{\nabla\eta}_{L^1}\sigma}{\delta},
    \]
    which is small uniformly in \(n\) after choosing \(\delta\) and then \(\sigma\) small.
    Every compact subset of \((0,T)\times\generalDomain\) is covered by finitely many cylinders \((\tau,T-\tau)\times B'\) of this kind, so the Riesz--Fr\'echet--Kolmogorov criterion~\cite[Corollary~4.27]{Brezis2011}, applied in space-time, gives precompactness in \(L^1_{\mathrm{loc}}((0,T)\times\generalDomain)\).

    A diagonal extraction gives a subsequence converging locally in \(L^1\) and a.e.~on \((0,T)\times\generalDomain\).
    Fix a compact \(K\subset\generalDomain\) and \(0<\tau<T/2\).
    By unit mass, the integral of \(\abs{\zext\rho^n-\zext\rho^l}\) over \(\bigl((0,\tau)\cup(T-\tau,T)\bigr)\times K\) is at most \(4\tau\).
    Local convergence on \([\tau,T-\tau]\times K\) and then \(\tau\downarrow0\) show that the subsequence is Cauchy in \(L^1((0,T)\times K)\).

    \emph{Global convergence for bounded \(\generalDomain\).}
    Take compact sets \(K_k\nearrow\generalDomain\).
    The equi-integrability estimate above gives
    \[
        \sup_n\int_0^T\!
        \int_{\generalDomain\setminus K_k}\zext\rho^n_t\dd{x}\dd{t}
        \le T\omega_U(\abs{\generalDomain\setminus K_k})\to0,
    \]
    since \(\generalDomain\) has finite measure.
    Together with convergence on each \((0,T)\times K_k\), this makes the subsequence Cauchy in \(L^1((0,T)\times\generalDomain)\).
\end{proof}

\subsubsection{Application to the solutions of the regularised problem}

We collect the bounds on \(\rho^\ve\) that are uniform in \(\ve\).

\begin{lemma}[Uniform estimates in \(\domain\)]\label{lem:uniform-estimates-approx}
    Fix \(T>0\).
    There is a constant \(C=C(T,\domain)\), which depends on \(T\), on \(\domain\) and on the data \(U\), \(V\), \(\kernel\) and \(\rho_0\), but not on \(\ve\), such that
    \begin{enumconclusion}
        \item\label{itm:unif-energy} for every \(t\in[0,T]\), \(\norm{\rho^\ve_t}_{L^1(\domain)}=1\), \(\freeEnergy^\ve(\rho^\ve_t)\le C\), \(\int_\domain\smoothU(\rho^\ve_t)\dd{x}\le C\) and \(\int_\domain U^+(\rho^\ve_t)\dd{x}\le C\),
        \item\label{itm:unif-dissipation} \(\int_0^T\!\int_\domain\abs{\velocity^\ve}^2\rho^\ve\dd{x}\dd{t}\le C\), where \(\velocity^\ve\) is the velocity~\eqref{eq:velocity} of the regularised data,
        \item\label{itm:unif-pressure} \(\sup_t\norm{\smoothP(\rho^\ve_t)}_{L^1(\domain)}+\int_0^T\norm{\nabla\smoothP(\rho^\ve_t)}_{L^1(\domain)}\dd{t}\le C\).
    \end{enumconclusion}
\end{lemma}
\begin{proof}
    The regularised data satisfy~\ref{itm:datum-B}--\ref{itm:grad-growth-B} uniformly in \(\ve\), so \Cref{sec:a-priori} applies with \(\ve\)-independent constants, and \(\secondMoment(\rho^\ve_t)\le R_\domain^2\).
    Mass is conserved by the no-flux condition.
    Since \(\rho^\ve\) is a classical solution and strictly positive on \(\cylpos\) by \Cref{thm:existence-approx}, the energy--dissipation identity holds on \([\tau,t]\) for every \(\tau>0\), and on \([0,t]\) by letting \(\tau\to0\), as \(\rho^\ve\in C(\cylcl)\) and \(\smoothU\) is continuous on \([0,\infty)\).
    Moreover, the uniform potential bounds and the integrable upper bound for \(\smoothU(f_\ve)\) in the proof of~\eqref{eq:initial-energy} bound \(\freeEnergy^\ve(\rho_0^\ve)\) uniformly for \(0<\ve\le\ve_0\).
    As \(\abs{\smoothV}\) and \(\abs{\smoothK}\) are bounded on \(\overline\domain\) and \(\overline\domain\times\overline\domain\) uniformly in \(\ve\), the bounds on \(\freeEnergy^\ve(\rho^\ve_t)\) and \(\int_\domain\smoothU(\rho^\ve_t)\dd{x}\) follow.
    The lower bound in~\eqref{eq:Uve-compare} and unit mass then give
    \[
        \int_\domain U(\rho^\ve_t)\dd{x}\le2\int_\domain\smoothU(\rho^\ve_t)\dd{x}+2C_{\mathrm{reg}}\bigl(\abs{\domain}+1\bigr)\le C,
    \]
    and \Cref{lem:FU-lower} with \(\secondMoment(\rho^\ve_t)\le R_\domain^2\) bounds \(\int_\domain U^+(\rho^\ve_t)\dd{x}\), which proves~\ref{itm:unif-energy}.
    By~\eqref{eq:U-neg-bound} and~\eqref{eq:potential-negative-parts} for the regularised data, \(\freeEnergy^\ve(\rho^\ve_t)\ge-C\), so the energy--dissipation identity gives~\ref{itm:unif-dissipation}.
    \Cref{lem:pressure-L1,lem:nabla-P-L1} give~\ref{itm:unif-pressure}, the drift being bounded since \(\nabla\smoothV\) and \(\nabla_x\smoothK\) are bounded on \(\overline\domain\) uniformly in \(\ve\).
\end{proof}

\begin{lemma}[Precompactness]\label{lem:local-precompactness-approx}
    For every \(T>0\), the family \(\{\rho^\ve\}_{\ve\in(0,\ve_0]}\) is precompact in \(L^1(\cyl)\).
\end{lemma}
\begin{proof}
    Let \((\ve_n)\) be any sequence in \((0,\ve_0]\).
    We apply \Cref{lem:compactness} with \(\generalDomain=\domain_n=\domain\) and \(P_n=P^{\ve_n}\).
    The hypothesis in~\ref{itm:cpt-energy} is part of \ref{itm:unif-energy}.
    For~\ref{itm:cpt-pressure}, the moduli are uniform in \(\ve\) by \ref{itm:reg-modulus}, \(\smoothP(\rho^\ve_t)\in W^{1,1}(\domain)\) by classical regularity, and the gradient bound is \ref{itm:unif-pressure}.
    For~\ref{itm:cpt-time}, the classical solutions satisfy~\eqref{eq:integrated-form-CE}, hence its weak form, with velocity \(\velocity^{\ve_n}\).
    The dissipation bound follows from \ref{itm:unif-dissipation}.
\end{proof}

\subsubsection{Proof of \texorpdfstring{\Cref{thm:main_existence_bounded}}{Theorem \ref{thm:main_existence_bounded}}}\label{sec:proof-bounded}

We prove that a subsequence of \((\rho^\ve)\) converges to a weak solution
\(\rho\) with initial datum \(\rho_0\) and unit mass at a.e.~time.

\begin{proof}[Proof of \Cref{thm:main_existence_bounded}]
    \emph{Compactness.}
    By \Cref{lem:local-precompactness-approx} on \((0,T_j)\) over a sequence \(T_j\to\infty\), and a diagonal argument, \(\rho^{\ve}\to\rho\) strongly in \(L^1(\cyl)\) and a.e.~for every \(T\), along a subsequence.
    As \(\norm{\rho^\ve_t}_{L^1(\domain)}=1\), the strong convergence gives \(\norm{\rho_t}_{L^1(\domain)}=1\) for a.e.~\(t\).

    \emph{The limit satisfies the equation.}
    Let \(\varphi\) be as in \Cref{def:weak_solution_bounded}, with \(\varphi=0\) for \(t\ge T\).
    We test~\eqref{eq:IBVP-aprox} with \(\varphi\) and integrate by parts once in time and twice in space.
    The spatial boundary terms vanish, giving~\eqref{eq:weak-form-bounded} for \(\rho^\ve\) with the regularised data.
    The terms with \(\partial_t\varphi\) and \(\varphi(0,\cdot)\) converge by the strong convergence and \(\rho_0^\ve\to\rho_0\) in \(L^1(\domain)\).
    The gradients \(\nabla\smoothV\) and \(\nabla_x\smoothK\) are bounded uniformly in \(\ve\) and converge to \(\nabla V\) and \(\nabla_x\kernel\) a.e.~in \(\domain\) and \(\domain\times\domain\).
    Since \(\rho^\ve\to\rho\) in \(L^1(\cyl)\), the drift terms converge: \(\abs{\rho^\ve\nabla\smoothV-\rho\nabla V}\le C\abs{\rho^\ve-\rho}+\rho\abs{\nabla\smoothV-\nabla V}\), where the last term tends to zero in \(L^1(\cyl)\) by dominated convergence, and similarly for the interaction term, since \(\iint_{\domain\times\domain}\abs{\rho^\ve_t(x)\rho^\ve_t(y)-\rho_t(x)\rho_t(y)}\dd{x}\dd{y}\le2\norm{\rho^\ve_t-\rho_t}_{L^1(\domain)}\).
    For the diffusion, \(\smoothP\to P\) locally uniformly on \([0,\infty)\), so \(\smoothP(\rho^\ve)\to P(\rho)\) a.e.
    By \ref{itm:unif-pressure} and \Cref{lem:sobolev-interpolation} with \(G=\domain\), \(\smoothP(\rho^\ve)\) is bounded in \(L^{1+1/d}(\cyl)\) uniformly in \(\ve\), hence equi-integrable, and Vitali's theorem gives \(\smoothP(\rho^\ve)\to P(\rho)\) in \(L^1(\cyl)\).

    \emph{Bounded data.}
    If \(\rho_0\in L^\infty(\domain)\) and the potentials satisfy~\eqref{eq:conf-bdry} and~\eqref{eq:laplacian-upper}, then by construction \(\norm{\rho_0^\ve}_{L^\infty}\le\zeta_\ve\norm{\rho_0}_{L^\infty}\), and the drifts \(E^\ve=\nabla(\smoothV+\Kope[\rho^\ve])\) satisfy \(\nabla\cdot E^\ve=\int_\domain\bigl(\Delta\smoothV+\Delta_x\smoothK(\cdot,y)\bigr)\rho^\ve_t(y)\dd{y}\le\Lambda+C_\psi\kappa_\ve\eqqcolon\Lambda_\ve\), uniformly in \(T\), by~\eqref{eq:reg-laplacian}, as \(\rho^\ve_t\) has unit mass.
    Hence \Cref{lem:bounds} gives \(\rho^\ve_t\le\zeta_\ve\norm{\rho_0}_{L^\infty}e^{\Lambda_\ve t}\), and, as \(\zeta_\ve\to1\) and \(\Lambda_\ve\to\Lambda\), the bound passes to the limit a.e.~in \(\cyl\).
    The remaining assertions on the pressure and velocity follow from \Cref{lem:bounded-properties} below.
\end{proof}

\subsubsection{Properties of the constructed solution}

Let \(\rho\) and the subsequence \(\rho^\ve\) be as in \Cref{sec:proof-bounded}, and let \(\freeEnergy^\ve\) be the energy of \Cref{sec:approximation}.
We identify the velocity of \(\rho\) and show that the solution satisfies the continuity equation with the no-flux boundary condition.
Testing this equation with \(\abs{x}^2\) and using the energy--dissipation inequality gives a bound on the second moment that is independent of the domain and prevents loss of mass in the approximation by balls in \Cref{sec:whole-space}.

\begin{lemma}[Properties of the bounded-domain solution]\label{lem:bounded-properties}
    There is \(\velocity\) such that, for every \(T>0\), \(\int_0^T\!
    \int_\domain\abs{\velocity}^2\rho\dd{x}\dd{t}<\infty\) and
    \begin{enumconclusion}
        \item\label{itm:bdd-momentum} \(-\rho\velocity=\nabla P(\rho)+\rho\nabla(V+\Kop[\rho])\) in \(\mathcal D'(\cyl;\R^d)\), and \(P(\rho)\in L^1(0,T;W^{1,1}(\domain))\),
        \item\label{itm:bdd-EDI} \(\freeEnergy(\rho_t)+\int_0^t\!\int_\domain\abs{\velocity_s}^2\rho_s\dd{x}\dd{s}\le\freeEnergy(\rho_0)\) for a.e.~\(t\in[0,T]\),
        \item\label{itm:bdd-flux} for every \(\varphi\in C^1(\overline\domain)\), the function \(t\mapsto\int_\domain\varphi\rho_t\dd{x}\) has weak derivative \(\int_\domain\nabla\varphi\cdot\velocity_t\rho_t\dd{x}\) on \((0,T)\),
        \item\label{itm:bdd-M2} \(\secondMoment(\rho_t)\le e^{\mathtt at}\bigl(\mathtt b+\mathtt a\secondMoment(\rho_0)\bigr)\) for a.e.~\(t\),
        with \(\mathtt a\ge1\) and \(\mathtt b\ge0\) depending only on \(d\), \(U\), \(\freeEnergy(\rho_0)\) and the constants \(c_V,c_\kernel\) in~\ref{itm:conf-B}, and not on \(\domain\).
    \end{enumconclusion}
\end{lemma}
\begin{proof}
    Fix \(T>0\).
    In \Cref{sec:proof-bounded} we proved that \(\rho^\ve\to\rho\) in \(L^1(\cyl)\), that \(\smoothP(\rho^\ve)\to P(\rho)\) in the same space, and that the drift fluxes converge there as well.
    Taking the spatial gradient of the pressure in the sense of distributions therefore gives
    \[
        \rho^\ve\velocity^\ve=-\nabla\smoothP(\rho^\ve)-\rho^\ve\nabla(\smoothV+\Kope) \overset{\ve\to0}{\longrightarrow} -\nabla P(\rho)-\rho\nabla(V+\Kop[\rho]) \quad\text{in }\mathcal D'(\cyl;\R^d).
    \]
    The dissipation is bounded uniformly in \(\ve\) by \Cref{lem:uniform-estimates-approx}.
    \Cref{lem:momentum-convergence} thus gives a field \(w\in L^2(\rho\dd{x}\dd{t};\R^d)\) such that the fluxes \(\rho^\ve\velocity^\ve\) converge weakly to \(\rho w\) in \(L^1(\cyl;\R^d)\).
    Identifying the two limits gives \(\nabla P(\rho)=-\rho w-\rho\nabla(V+\Kop[\rho])\).
    Both terms on the right belong to \(L^1(\cyl)\), so \(P(\rho)\in L^1(0,T;W^{1,1}(\domain))\).
    On \(\{\rho>0\}\), division by \(\rho\) identifies \(w\) with the velocity \(\velocity\) in~\eqref{eq:velocity}.
    With \(\velocity=0\) on \(\{\rho=0\}\), we have \(\rho\velocity=\rho w\) a.e., which proves~\ref{itm:bdd-momentum} and the finite dissipation bound.
    Formula~\eqref{eq:velocity} defines the same field on overlapping time intervals.

    To pass the energy inequality to the limit, take a further subsequence such that, for a.e.~\(t\), \(\rho^\ve_t\to\rho_t\) in \(L^1(\domain)\) and a.e.~in \(\domain\).
    Fix such a time.
    Local uniform convergence of \(\smoothU\) gives \(\smoothU(\rho^\ve_t)\to U(\rho_t)\) a.e.
    By~\eqref{eq:Uve-compare}, \(\smoothU(s)\ge\tfrac12 U(s)-C_{\mathrm{reg}}(1+s)\), whose right-hand side is bounded below on \([0,\infty)\) by superlinearity.
    Since \(\domain\) has finite measure, Fatou's lemma gives \(\int_\domain U(\rho_t)\dd{x}\le\liminf_{\ve\to0}\int_\domain\smoothU(\rho^\ve_t)\dd{x}\).
    The potential energies converge because \(\smoothV\to V\) and \(\smoothK\to\kernel\) uniformly and the densities converge in \(L^1(\domain)\).
    For the interaction term, unit mass gives \(\iint_{\domain\times\domain}\abs{\rho^\ve_t(x)\rho^\ve_t(y)-\rho_t(x)\rho_t(y)}\dd{x}\dd{y}\le2\norm{\rho^\ve_t-\rho_t}_{L^1(\domain)}\).
    Using this lower bound and the initial energy estimate~\eqref{eq:initial-energy}, we pass to the limit in the classical energy--dissipation identities by \Cref{cor:EDI-stability}, obtaining~\ref{itm:bdd-EDI}.

    For \(\varphi\in C^1(\overline\domain)\), integrate the classical no-flux equation from \(0\) to \(t\).
    The initial data converge in \(L^1(\domain)\), and the weak \(L^1\) convergence of the fluxes allows us to test against the bounded field \(\ind_{(0,t)}\nabla\varphi\).
    Passing to the limit at each time of \(L^1(\domain)\) convergence gives
    \[
        \int_\domain\varphi\rho_t\dd{x} =\int_\domain\varphi\rho_0\dd{x} +\int_0^t\!
        \int_\domain\nabla\varphi\cdot\rho_s\velocity_s\dd{x}\dd{s}
        \qquad\text{for a.e.~}t\in(0,T).
    \]
    The right-hand side is the absolutely continuous representative of the pairing and has the derivative in~\ref{itm:bdd-flux}.

    Finally, take \(\varphi(x)=\abs{x}^2\) in this identity and set \(\lambda=1+\bar{\mathtt c}_2\).
    Multiply the moment identity by \(\lambda\) and add it to~\ref{itm:bdd-EDI}.
    The estimate \(2\lambda x\cdot\velocity\le\lambda^2\abs{x}^2+\abs{\velocity}^2\) lets us cancel the dissipation on both sides.
    The lower bound \(\freeEnergy(\rho_t)\ge-\bar{\mathtt c}_1-\bar{\mathtt c}_2 \secondMoment(\rho_t)\) then gives
    \[
        \secondMoment(\rho_t)\le\freeEnergy(\rho_0)+\bar{\mathtt c}_1+\lambda \secondMoment(\rho_0) +\lambda^2\int_0^t \secondMoment(\rho_s)\dd{s} \qquad\text{for a.e.~}t\in(0,T).
    \]
    Since \(\secondMoment(\rho_t)\le R_\domain^2\), Gr\"onwall's inequality gives~\ref{itm:bdd-M2} with \(\mathtt a=\lambda^2\) and \(\mathtt b=\freeEnergy(\rho_0)^++\bar{\mathtt c}_1\).
    The constants \(\bar{\mathtt c}_1,\bar{\mathtt c}_2\) depend only on \(d,U,c_V,c_\kernel\).
\end{proof}

\section{Existence in \texorpdfstring{\(\R^d\)}{Rd}}\label{sec:whole-space}

We prove \Cref{thm:main_existence_Rd} by applying the construction of \Cref{sec:bounded} on balls \(B_R\) and letting \(R\to\infty\).
Two issues arise: local compactness does not prevent mass from escaping to infinity, and the interaction force may be unbounded in the far variable.
We address them by the second-moment bound and by the exponent \(\gamma>0\) in~\eqref{eq:grad-growth-kernel}, respectively.
We will prove existence of solutions under the following notion.
\begin{definition}[Weak solution in \(\R^d\)]
    \label{def:weak_solution_Rd}
    Let \(V\in W^{1,\infty}_{\mathrm{loc}}(\R^d)\).
    A non-negative \(\rho\in L^1_{\mathrm{loc}}([0,\infty)\times\R^d)\) is a weak solution to \eqref{eq:ade} with initial datum \(\rho_0\) if \(P(\rho) \in L^1_{\mathrm{loc}}([0,\infty) \times \R^d)\), \(\nabla \Kop[\rho] \in L^\infty_{\mathrm{loc}}([0,\infty) \times \R^d)\), and, for any test function \(\varphi \in C_c^\infty([0,\infty)\times\R^d)\), the following identity holds:
    \begin{equation}
        \label{eq:weak_form_Rd_unified}
        \int_0^\infty \int_{\R^d} \Bigl[ \rho\,\partial_t\varphi + P(\rho) \Delta\varphi - \rho \nabla\varphi \cdot \nabla\bigl(V + \Kop[\rho]\bigr) \Bigr] \dd x \dd t + \int_{\R^d} \varphi(0,\cdot) \rho_0 \dd x = 0.
    \end{equation}
\end{definition}

\subsection{Truncated data}\label{sec:truncation}
In this section we adapt the datum $\rho_0$ to the approximating problems.
We truncate the datum to \(B_R\) and restore the unit mass,
\[
    \rho_0^R\coloneqq\zeta_R\,\rho_0\ind_{B_R}, \qquad \zeta_R\coloneqq\Bigl(\int_{B_R}\rho_0\dd{x}\Bigr)^{-1},
\]
and fix \(R_0\ge2\) with \(\zeta_R\le2\) for \(R\ge R_0\).
Let \(\freeEnergy_R\) be the free energy~\eqref{eq:free-energy} in \(B_R\).
Then \(\rho_0^R\to\rho_0\) in \(L^1(\R^d)\), \(\secondMoment(\rho_0^R)\le2\secondMoment(\rho_0)\), and \(\freeEnergy_R(\rho_0^R)=\freeEnergy(\rho_0^R)\le \freeEnergyBound\), with \(\freeEnergyBound\) independent of \(R\).
Indeed, \(\int U^+(\rho_0)\), \(\int\abs{V}\rho_0\) and \(\iint\abs{\kernel(x,y)}\rho_0(x)\rho_0(y)\dd{x}\dd{y}\) are finite by~\eqref{eq:potential-energy-bound}, and \(\rho_0^R\le2\rho_0\).
On \(\{\rho_0\ge w_0\}\), a set of measure at most \(1/w_0\), \ref{itm:doubling-B} gives \(U^+(2\rho_0)\le C_U\bigl(1+2U^+(\rho_0)\bigr)\), and on \(\{\rho_0<w_0\}\) we have \(U^+(2\rho_0)\le\rho_0\,U^+(2w_0)/w_0\), because \(U(s)/s\) is non-decreasing.

Let \(\rho^R\), \(R\ge R_0\), be the solution constructed in \Cref{sec:proof-bounded} in \(\domain=B_R\) with datum \(\rho_0^R\), and \(\zext\rho^R\) its extension by zero.
By \Cref{lem:bounded-properties}, it has a velocity \(\velocity^R\) with \(\rho^R\velocity^R=-\bigl(\nabla P(\rho^R)+\rho^R\nabla(V+\Kop[\rho^R])\bigr)\), satisfies the energy--dissipation inequality for \(\freeEnergy_R\), the continuity equation \ref{itm:bdd-flux}, and the moment bound \ref{itm:bdd-M2}, whose constants are independent of \(R\), since \(\freeEnergy_R(\rho_0^R)\le \freeEnergyBound\).

\subsection{Compactness}

We first collect the bounds on \(\rho^R\) that are uniform in \(R\).

\begin{lemma}[Uniform estimates on balls]\label{lem:Rd-apriori}
    Fix \(T>0\). There are \(\momentBound\) and \(C\), depending on \(T\) and independent of \(R\ge R_0\), such that
    \begin{enumconclusion}
        \item\label{itm:Rd-energy} For a.e.~\(t\in(0,T)\), the mass, energy and second moment satisfy
        \[
            \norm{\rho^R_t}_{L^1}=1,\qquad
            \freeEnergy(\rho^R_t)=\freeEnergy_R(\rho^R_t)\le \freeEnergyBound,\qquad
            \secondMoment(\rho^R_t)\le\momentBound.
        \]
        Moreover, with \(\majorant(x,y)\coloneqq1+\abs{\kernel(x,y)}+\abs{x}^2+\abs{y}^2\),
        \[
            \int U^+(\rho^R_t)\dd{x}+\int\abs{V}\rho^R_t\dd{x}
            +\iint\majorant(x,y)\rho^R_t(x)\rho^R_t(y)\dd{x}\dd{y}\le C.
        \]
        \item\label{itm:Rd-dissipation} \(\int_0^T\!\int_{B_R}\abs{\velocity^R}^2\rho^R\dd{x}\dd{t}\le C\), and, for every \(r>0\) and \(R\ge2r\), \(\int_0^T\!\int_{B_r}\abs{\nabla P(\rho^R)}\dd{x}\dd{t}\le C_r\), with \(C_r\) depending on \(r\) and \(T\) and independent of \(R\).
    \end{enumconclusion}
\end{lemma}
\begin{proof}
    The quadratic lower-bound constants are independent of \(R\), and the initial bounds \(\freeEnergy_R(\rho_0^R)\le \freeEnergyBound\) and \(\secondMoment(\rho_0^R)\le2\secondMoment(\rho_0)\) are uniform in \(R\).
    The energy bound follows from the energy--dissipation inequality, and the moment bound from \ref{itm:bdd-M2}.
    Then, \eqref{eq:potential-energy-bound} gives the rest of~\ref{itm:Rd-energy}, and, as in the proof of \Cref{lem:nabla-P-L1}, the energy--dissipation inequality in \ref{itm:bdd-EDI} and \(\freeEnergy_R(\rho^R_t)=\freeEnergy(\rho^R_t)\ge-\bar{\mathtt c}_1-\bar{\mathtt c}_2\momentBound\) give the dissipation bound in~\ref{itm:Rd-dissipation}.
    For \(R\ge2r\), \Cref{lem:potential-gradient-bound,lem:nabla-P-L1} with \(A=B_r\) give the bound on \(\nabla P(\rho^R)\), with \(C_r\) depending also on \(\norm{\nabla V}_{L^\infty(B_r)}\).
\end{proof}

\begin{lemma}[Precompactness in \texorpdfstring{\(\R^d\)}{Rd}]\label{lem:Rd-precompactness}
    Let \(\zext\rho^R\) denote the extension of \(\rho^R\) by zero to \((0,\infty)\times\R^d\).
    Every sequence \(R\to\infty\) has a subsequence \((R_k)\) such that \(\zext\rho^{R_k}\) converges to a density \(\rho\) a.e.\ on \((0,\infty)\times\R^d\) and strongly in \(L^1((0,T)\times\R^d)\) for every \(T>0\).
\end{lemma}
\begin{proof}
    Let \(R_n\to\infty\). We apply \Cref{lem:compactness} with \(\generalDomain=\R^d\), \(\domain_n=B_{R_n}\) and \(P_n=P\).
    The hypothesis in~\ref{itm:cpt-energy} is part of \ref{itm:Rd-energy}.
    For~\ref{itm:cpt-pressure}, every ball \(B\) lies in some \(B_r\), on which \ref{itm:Rd-dissipation} bounds \(\nabla P(\rho^R)\) for \(R\ge2r\), and \(P(\rho^R_t)\in W^{1,1}(B_R)\) for a.e.~\(t\) by \ref{itm:bdd-momentum}.
    The hypothesis in~\ref{itm:cpt-time} follows from the integrated form of \ref{itm:bdd-flux} with velocity \(\velocity^{R_n}\) and the dissipation bound in \ref{itm:Rd-dissipation}.
    Applying the lemma for integer time horizons and taking a diagonal subsequence gives \(\zext\rho^{R_k}\to\rho\) a.e.\ on \((0,\infty)\times\R^d\) and in \(L^1((0,T)\times B_j)\) for every \(T>0\) and \(j\in\N\).

    The second-moment bound gives global convergence. Fix \(T>0\).
    Since \(\int_{\R^d\setminus B_j}\zext\rho^R_t\dd{x}\le\momentBound j^{-2}\) for a.e.~\(t\), the mass of \(\zext\rho^{R_k}\) on \((0,T)\times(\R^d\setminus B_j)\) is at most \(T\momentBound/j^2\), and Fatou's lemma gives the same bound for \(\rho\).
    Splitting the \(L^1\) norm at \(B_j\) and using the convergence on \((0,T)\times B_j\) along the diagonal subsequence, we obtain
    \[
        \limsup_{k\to\infty}\norm{\zext\rho^{R_k}-\rho}_{L^1((0,T)\times\R^d)}
        \le\frac{2T\momentBound}{j^2},
    \]
    and letting \(j\to\infty\) gives the convergence on \((0,T)\times\R^d\).
\end{proof}

To pass to the limit in the interaction flux, we control the contribution from the far field using the condition \(\gamma>0\) in~\ref{itm:grad-growth-B}.

\begin{lemma}[Stability of the interaction term]\label{lem:Rd-interaction-stability}
    Let \(\varrho^n\ge0\) have mass at most one, \(\varrho^n\to\varrho\) in \(L^1((0,T)\times\R^d)\), and
    \[
        \esssup_t \secondMoment(\varrho^n_t)\le\momentBound, \qquad \esssup_t\iint\majorant(x,y)\varrho^n_t(x)\varrho^n_t(y)\dd{x}\dd{y}\le C,
    \]
    with \(\majorant\) as in~\ref{itm:Rd-energy}.
    If \(\gamma>0\) in~\ref{itm:grad-growth-B}, then \(\varrho^n\nabla\Kop[\varrho^n]\to\varrho\nabla\Kop[\varrho]\) in \(L^1((0,T)\times B_r)\) for every \(r>0\).
\end{lemma}
\begin{proof}
    By Fatou's lemma, \(\varrho\) satisfies the same bounds.
    Fix \(\ell>r\) and split \(\nabla\Kop\) into the integrals over \(B_\ell\) and \(\R^d\setminus B_\ell\) in \(y\).
    The first part converges, since \(\nabla_x\kernel\) is essentially bounded on \(B_r\times B_\ell\).
    For the second, by~\eqref{eq:grad-growth-kernel} and the H\"older and Chebyshev inequalities, for \(f\in\{\varrho^n,\varrho\}\),
    \[
        \int_0^T\!\!\int_{B_r}\int_{\R^d\setminus B_\ell}\abs{\nabla_x\kernel(x,y)}f_t(x)f_t(y)\dd{y}\dd{x}\dd{t}
        \le T\Lambda_KC^{1-\gamma}\Bigl(\frac{\momentBound}{\ell^2}\Bigr)^{\gamma},
    \]
    which vanishes as \(\ell\to\infty\), uniformly in \(n\).
\end{proof}
\begin{remark}[The case \(\gamma=0\)]\label{rem:gamma-zero}
    For \(\gamma=0\) the conclusion may fail.
    Let \(g(x)\coloneqq(1+\abs{x}^2)^{1/2}\) and \(\kernel(x,y)\coloneqq\abs{y}^2g(x)+\abs{x}^2g(y)\), which satisfies~\ref{itm:struct-B}, \ref{itm:conf-B} and~\eqref{eq:grad-growth-kernel} with \(\gamma=0\) only.
    Then \(\nabla\Kop[\varrho]=\secondMoment(\varrho)\nabla g+2x\int g\varrho\dd{y}\), and moving mass \(1/n\) to distance \(\sqrt n\) changes \(\varrho\) by \(2/n\) in \(L^1\) but raises \(\secondMoment(\varrho)\) by one in the limit.
    For this kernel, passing to the limit therefore requires uniform integrability of the second moment, which our estimates do not give.
\end{remark}

\subsection{Proof of \Cref{thm:main_existence_Rd}}\label{sec:proof-main}

\begin{proof}
    By \Cref{lem:Rd-apriori}, the solutions \(\rho^R\) satisfy bounds independent of \(R\), and we now let \(R\to\infty\).

    \emph{Compactness.}
    Let \(\rho\) be the limit constructed in \Cref{lem:Rd-precompactness} and take \(R\to\infty\) along its diagonal subsequence.
    As \(\norm{\zext\rho^R_t}_{L^1}=1\), the convergence in \(L^1((0,T)\times\R^d)\) gives \(\norm{\rho_t}_{L^1}=1\) for a.e.~\(t\), so mass is conserved.

    \emph{Limit in the equation.}
    Fix \(\varphi\in C_c^\infty([0,\infty)\times\R^d)\) with \(\supp\varphi\subset[0,T)\times B_{r_0}\) and let \(R\ge2r_0\).
    Then \(\varphi\) is admissible in~\eqref{eq:weak-form-bounded} for \(\rho^R\).
    The terms with \(\partial_t\varphi\) and \(\varphi(0,\cdot)\) converge by the strong convergence and \(\rho_0^R\to\rho_0\), and the external-potential term since \(\nabla V\cdot\nabla\varphi\) is bounded.
    The interaction term converges by \Cref{lem:Rd-interaction-stability}, whose hypotheses hold by \ref{itm:Rd-energy}.
    For the diffusion term, \(P(\rho^R)\to P(\rho)\) a.e., and the bounds of \Cref{lem:pressure-L1}, uniform in \(R\) and \(t\) by \ref{itm:Rd-energy}, and of \ref{itm:Rd-dissipation} on \(B_{r_0}\), with \Cref{lem:sobolev-interpolation} for \(G=B_{r_0}\), make \(P(\rho^R)\) equi-integrable on \((0,T)\times B_{r_0}\), so it converges in \(L^1\) by Vitali's theorem.
    Hence \(\rho\) satisfies~\eqref{eq:weak_form_Rd_unified}.
    Finally, for a.e.~\(t\), Fatou's lemma passes the second-moment bound and the bounds on the non-negative energy terms in \ref{itm:Rd-energy} to \(\rho_t\). In particular, \(\int U(\rho_t)\le\int U^+(\rho_t)\le C\), and summing the bounds on \(\int U^+(\rho_t)\), \(\int\abs{V}\rho_t\) and \(\tfrac12\iint\abs{\kernel(x,y)}\rho_t(x)\rho_t(y)\dd{x}\dd{y}\) gives \(\freeEnergy(\rho_t)\le C\).
    Thus \(P(\rho)\in L^1_{\mathrm{loc}}\) by \Cref{lem:pressure-L1}, and \(\nabla\Kop[\rho]\in L^\infty_{\mathrm{loc}}\) by \Cref{lem:K-field-local-bound}.

    \emph{Velocity.}
    Let \(Q=(0,T)\times\R^d\).
    For \(\psi\in C_c^\infty(Q;\R^d)\) supported in \((0,T)\times B_r\) and \(R\ge2r\),
    \[
        \int_Q\zext\rho^R\velocity^R\cdot\psi\dd{x}\dd{t}=\int_Q\Bigl[P(\rho^R)\,\nabla\cdot\psi-\rho^R\nabla\bigl(V+\Kop[\rho^R]\bigr)\cdot\psi\Bigr]\dd{x}\dd{t},
    \]
    which converges to the same expression with \(\rho\) in place of \(\rho^R\), by the convergence of \(P(\rho^R)\) in \(L^1((0,T)\times B_r)\), the boundedness of \(\nabla V\) on \(B_r\) and \Cref{lem:Rd-interaction-stability}.
    Moreover, the dissipation \(\int_Q\abs{\velocity^R}^2\rho^R\dd{x}\dd{t}\) is bounded uniformly in \(R\) by \ref{itm:Rd-dissipation}.
    Applying \Cref{lem:momentum-convergence} to \(\zext\rho^R\) and the velocities \(\velocity^R\) extended by zero gives \(w\in L^2(\rho\dd{x}\dd{t};\R^d)\) with \(\zext\rho^R\velocity^R\weakconv\rho w\) weakly in \(L^1(Q;\R^d)\) and
    \[
        \int_Q\abs{w}^2\rho\dd{x}\dd{t}\le\liminf_{R\to\infty}\int_Q\abs{\velocity^R}^2\rho^R\dd{x}\dd{t}<\infty.
    \]
    Hence \(\rho w=-\bigl(\nabla P(\rho)+\rho\nabla(V+\Kop[\rho])\bigr)\) in \(\mathcal D'(Q;\R^d)\).
    As \(\rho w\), \(P(\rho)\) and the drift term are integrable on \((0,T)\times B_r\), \(P(\rho)\in L^1(0,T;W^{1,1}(B_r))\), and, as in the proof of \Cref{lem:bounded-properties}, \(\rho w=\rho\velocity\).
\end{proof}

\subsection{Energy--dissipation inequality}\label{sec:Rd-EDI}

By \Cref{rem:F-not-lsc}, the energy lower bound of \Cref{cor:EDI-stability} may fail in \(\R^d\) when the negative parts of the potentials grow quadratically.
It holds when they grow more slowly, and then the constructed solution satisfies the energy--dissipation inequality.

\begin{proposition}[Energy--dissipation inequality in \texorpdfstring{\(\R^d\)}{Rd}]\label{prop:Rd-EDI}
    Under the hypotheses of \Cref{thm:main_existence_Rd}, assume, in addition, that there are \(\delta\in(0,2]\) and \(c\ge0\) such that for all \(x,y\in\R^d\)
    \begin{equation}\label{eq:subquadratic}
        V(x)\ge-c\bigl(1+\abs{x}^{2-\delta}\bigr),
        \qquad
        \kernel(x,y)\ge-c\bigl(1+\abs{x}^{2-\delta}+\abs{y}^{2-\delta}\bigr).
    \end{equation}
    Then the solution \(\rho\) constructed in \Cref{sec:proof-main} and its velocity~\eqref{eq:velocity} satisfy the energy--dissipation inequality
    \[
        \freeEnergy(\rho_t)+\int_0^t\!\int_{\R^d}\abs{\velocity_s}^2\rho_s\dd{x}\dd{s}\le\freeEnergy(\rho_0)
        \qquad\text{for a.e.\ }t>0.
    \]
\end{proposition}
In particular, this holds when \(V\) and \(\kernel\) are bounded below.
\begin{proof}
    Fix \(T>0\).
    We apply \Cref{cor:EDI-stability} in \(Q=(0,T)\times\R^d\) to \(\zext\rho^R\) and the velocities \(\velocity^R\) extended by zero, with the same functional \(\freeEnergy\) for every \(R\).
    This is possible because \(U(0)=0\) gives \(\freeEnergy(\zext\rho^R_t)=\freeEnergy_R(\rho^R_t)\).
    The energy--dissipation inequality is therefore \ref{itm:bdd-EDI}.
    The density convergence, flux convergence and dissipation bound were established in \Cref{sec:proof-main}, where the limit momentum was identified as \(\rho\velocity\).

    To prove the energy lower bound, take a further subsequence along which at a.e.~\(t\) we have \(\zext\rho^R_t\to\rho_t\) in \(L^1(\R^d)\) and a.e., and \(\secondMoment(\zext\rho^R_t)\le\momentBound\).
    If \(\vartheta\ge0\) is locally bounded with \(\vartheta(x)/\abs{x}^2\to0\) as \(\abs{x}\to\infty\), then splitting at radius \(\ell\),
    \[
        \int\vartheta\,\abs{\zext\rho^R_t-\rho_t}\dd{x}\le\sup_{B_\ell}\vartheta\,\norm{\zext\rho^R_t-\rho_t}_{L^1}+2\momentBound\sup_{\abs{x}\ge\ell}\frac{\vartheta(x)}{\abs{x}^2},
    \]
    so \(\int\vartheta\zext\rho^R_t\to\int\vartheta\rho_t\).
    We use this with \(\vartheta=1+\abs{x}\) and \(\vartheta=1+\abs{x}^{2-\delta}\). For the second weight the tail term is bounded by \(2\momentBound(\ell^{-2}+\ell^{-\delta})\), which tends to zero since \(\delta>0\).
    By~\eqref{eq:U-neg-weighted} and~\eqref{eq:subquadratic}, the functions
    \[
        U(\varrho)+4\mathtt m(1+\abs{x})\bigl(e^{-\abs{x}}+\varrho\bigr),
        \qquad
        \bigl(V+c(1+\abs{x}^{2-\delta})\bigr)\varrho,
        \qquad
        \bigl(\kernel(x,y)+c(1+\abs{x}^{2-\delta}+\abs{y}^{2-\delta})\bigr)\varrho(x)\varrho(y)
    \]
    are non-negative for \(\varrho\in\{\zext\rho^R_t,\rho_t\}\), and they converge a.e.\ by the continuity of \(U\), \(V\) and \(\kernel\).
    Fatou's lemma applies to each, and, by unit mass, the integrals of the added terms converge.
    Subtracting them gives \(\freeEnergy(\rho_t)\le\liminf_R\freeEnergy(\zext\rho^R_t)\).

    For the initial energy bound, \(\freeEnergy(\rho_0^R)\to\freeEnergy(\rho_0)\) by dominated convergence: \(\rho_0^R\to\rho_0\) a.e., \(\rho_0^R\le2\rho_0\), \(U^+(\rho_0^R)\le U^+(2\rho_0)\), since \(U(s)/s\) is non-decreasing, \(U^-(\rho_0^R)\le4\mathtt m(1+\abs{x})(e^{-\abs{x}}+2\rho_0)\) by~\eqref{eq:U-neg-weighted}, and the bounds of \Cref{sec:truncation} on \(\rho_0\) make the dominating functions integrable.

    \Cref{cor:EDI-stability} gives~\eqref{eq:EDI-limit}, with \(\rho w=\rho\velocity\) as in \Cref{sec:proof-main}.
\end{proof}

\section*{Acknowledgments}
The research of DGC is supported by grant RYC2022-037317-I from the Spanish Government.
The research of DGC and WW is partially supported by grant PID2023-151120NA-I00 from Agencia Estatal de Investigaci\'on of the Spanish Government.
The work of IC is supported by Narodowe Centrum Nauki (NCN grant 2019/34/E/ST1/00120). The authors express gratitude to Initiative of Excellence Research University (IDUB) at University of Warsaw.

\section*{Declaration of use of Artificial Intelligence}
During the preparation of this work the authors used ChatGPT (OpenAI) and Claude (Anthropic) for literature searches, for exploring possible lines of argument, and for drafting parts of the proofs, the English text, the \LaTeX{} source and the figures.
After using these tools, the authors reviewed, verified and edited the content as needed and take full responsibility for the content of the publication.

\printbibliography
\end{document}